\documentclass[%
 aip,floatfix,raggedbottom,
 amsmath,amssymb,
 reprint,%
]{revtex4-1}

\usepackage{graphicx}% Include figure files
\usepackage{dcolumn}% Align table columns on decimal point
\usepackage{bm}% bold math
\usepackage[ruled,vlined,linesnumbered]{algorithm2e}
\usepackage[utf8]{inputenc}
\usepackage[T1]{fontenc}
\usepackage{mathptmx}
\usepackage{etoolbox}
\usepackage{amsmath}
\usepackage{booktabs}
\usepackage{multirow}
\usepackage{xcolor}
\usepackage[hidelinks]{hyperref}
\usepackage{booktabs}

\makeatletter
\def\@email#1#2{%
 \endgroup
 \patchcmd{\titleblock@produce}
  {\frontmatter@RRAPformat}
  {\frontmatter@RRAPformat{\produce@RRAP{*#1\href{mailto:#2}{#2}}}\frontmatter@RRAPformat}
  {}{}
}%
\makeatother
\begin{document}

\title{
Action-Informed Operator Learning for Optimal Control of Tracers
in Steady Vortical Flow
}

\author{Qian Serena Hou}
\email{qhou637@connect.hkust-gz.edu.cn}
\affiliation{
Thrust of Advanced Materials and Guangzhou Municipal Key Laboratory
of Materials Informatics,
The Hong Kong University of Science and Technology (Guangzhou),
Guangzhou, China
}

\author{Zecheng Gan}
\email[Corresponding author: \href{mailto:zechenggan@ust.hk}{zechenggan@ust.hk}; ]{zechenggan@hkust-gz.edu.cn}
\affiliation{
Thrust of Advanced Materials and Guangzhou Municipal Key Laboratory
of Materials Informatics,
The Hong Kong University of Science and Technology (Guangzhou),
Guangzhou, China
}
\affiliation{
Department of Mathematics,
The Hong Kong University of Science and Technology,
Hong Kong SAR, China
}
\begin{abstract}
Optimal control of passive tracers in steady vortical flow poses a
challenging nonconvex optimization problem, making repeated numerical
solutions very costly. We develop an action-informed operator-learning
method to solve this optimal control problem for varying initial and
terminal positions at a prescribed travel time $T$. We first construct a forward operator using attention
and random Fourier features, and train it to predict trajectories by
minimizing the control action. For more challenging
long-time optimal control problems, we develop a hybrid solver that
stitches and refines predictions from sequentially trained forward and
reverse operators. Numerical experiments in a two-dimensional Stuart flow over
$T\in[0.01,64]$ show that the forward operator predicts trajectories in only a
few milliseconds. The hybrid solver refines these predictions in a
few seconds, yet reduces mean online runtime by a factor of
$8.2$--$11.4$ compared with a multistart numerical baseline with
candidate screening. A short-time expansion predicts
the initial quadratic increase in path length between neighboring
vortex centers, in agreement with the numerical results.
Unexpectedly, the fraction of total control cost spent along
streamlines varies nonmonotonically with $T$, suggesting a changing
balance between crossing streamlines and adjusting speed to meet the
prescribed arrival time.
\end{abstract}

\maketitle

\section{Introduction}
\label{sec:introduction}

In a steady two-dimensional incompressible flow, an uncontrolled tracer
remains on a streamline. Moving it between recirculating regions therefore
requires external control, whose cost depends on both the trajectory and
the time available. Here, we consider a passive tracer whose motion does
not affect the prescribed flow. For given initial and terminal positions
and a prescribed travel time, we seek a trajectory that minimizes the
control action, defined as the time integral of the squared velocity
difference between the tracer and the fluid.

Finding a minimum-action trajectory is a challenging nonconvex
optimization problem even in a steady flow. At longer
travel times, competing paths can make different numbers of turns around
a vortex and incur substantially different control costs. The local
minimum reached by a solver can then depend strongly on its initial
guess. Running the optimization from
multiple initial guesses and retaining the path with the lowest final
action can help identify a lower-cost solution. Repeating this search
for each new pair of initial and terminal positions becomes very costly
in applications that require many trajectory queries.

Optimal control theory has been used to study minimum-energy transport
in vortex flows. In point-vortex flows, Balsa et al.~\cite{balsa2021minimum}
used Pontryagin's maximum principle and numerical shooting to compute
candidate optimal paths between prescribed endpoints.
For ocean navigation, Subramani
et al.~\cite{subramani2017energy} optimized vehicle speeds and headings
to obtain energy-efficient paths for different arrival times.
The quadratic control action considered here
also arises in stochastic dynamics: for additive isotropic noise,
it is proportional to the Freidlin--Wentzell action, whose minimizers
describe the most probable paths in the small-noise
limit~\cite{freidlin2012random}. Direct minimum-action
methods optimize the interior points of a discretized
path~\cite{e2004minimum}. Kikuchi et al.~\cite{kikuchi2020ritz} developed
a spectral Ritz method that optimizes the coefficients of a Chebyshev
path representation.

Neural networks offer another way to represent and optimize these paths.
In deep gMAM, Simonnet~\cite{simonnet2023computing} represents the path
with a neural network and minimizes the geometric action.
Chang, Yang, and Zhao~\cite{chang2024deepaction}
developed a deep least-action method for initial--terminal problems in
Newtonian dynamics and wave equations.

For repeated
calculations, operator learning approximates the map from problem inputs
to solutions~\cite{lu2021learning,li2020fourier}.
Variational objectives also allow operator learning
without solution labels, as demonstrated for mean-field
games~\cite{huang2025unsupervised} and dissipative
equations~\cite{chang2026onsager}. For the latter, the network learns a
state-to-flux map by minimizing the Onsager Rayleighian.
More closely related to the present problem, Pooladian
et al.~\cite{pooladian2024neural} trained a network to predict spline
coefficients from the initial and terminal positions by minimizing the
Lagrangian action. Their method uses these paths to compute optimal
transport between probability measures.

Here, we develop an action-informed operator-learning
method for repeated optimal control queries in a prescribed vortical
flow. The forward operator predicts trajectories directly from the
initial and terminal positions. The network uses multi-head
attention~\cite{vaswani2017attention} and encodes the normalized time
coordinate with random Fourier features (RFF)~\cite{rahimi2007random}.
Both positions can vary between queries, while a separate model is
trained for each prescribed travel time. Training minimizes the discretized action, with both endpoint
conditions enforced exactly by the path representation.
For more challenging long-time problems, a
forward--reverse hybrid solver refines the learned trajectories. The
reverse operator is initialized from the forward model and trained
with exchanged endpoints and reversed drift. After reversing its
prediction in time, we stitch compatible segments of the two paths
near the saddle and locally refine the lowest-action candidate. The
hybrid solver thus refines one learned path per query, whereas the
baseline independently optimizes several geometrically constructed
candidates selected by their initial action.

We evaluate the method in a steady Stuart flow~\cite{stuart1967finite},
which has closed streamlines around vortex centers and saddle points
between neighboring vortices. Numerical experiments cover symmetric and
asymmetric configurations of the initial and terminal positions, with
travel times ranging from $T=0.01$ to $T=64$. We assess the forward
operator and hybrid solver by comparing their action values and runtimes
with those of a numerical baseline. The forward operator predicts
trajectories in a few milliseconds. The full hybrid procedure takes a
few seconds per trajectory, yet reduces mean online runtime by a factor
of $8.2$--$11.4$ relative to the baseline.

For control between neighboring vortex centers, a
short-time expansion explains how the path departs from the straight-line
limit. It develops an $O(T)$ transverse deflection into a region where
the flow aids its longitudinal motion, but its length increases only
at order $T^2$, in agreement with the numerical results. For the same
center-to-center paths, we also resolve the control cost into components
along and normal to the local streamlines. Both component costs decrease
with $T$, yet the fraction spent along streamlines first increases and
then decreases.
This nonmonotonic behavior suggests a changing balance between crossing
streamlines and adjusting the tracer speed to meet the prescribed
arrival time.

\section{Action-Informed Forward--Reverse Operator Learning}
\label{sec:method}

\subsection{Action Formulation}
\label{sec:action_formulation}

Let $\boldsymbol{X}(t)\in\mathbb R^2$ denote the position of a passive tracer
in a prescribed steady, incompressible flow $\boldsymbol{b}$. To steer the tracer
from $\boldsymbol{X}_0$ to $\boldsymbol{X}_T$ in a prescribed time $T>0$, we apply
a control velocity $\boldsymbol{r}(t)\in\mathbb R^2$ to the tracer while
leaving the background flow unchanged. Its motion then satisfies
\begin{equation}
    \dot{\boldsymbol{X}}(t)=\boldsymbol{b}(\boldsymbol{X}(t))+\boldsymbol{r}(t),
    \qquad \boldsymbol{X}(0)=\boldsymbol{X}_0,\quad \boldsymbol{X}(T)=\boldsymbol{X}_T.
    \label{eq:controlled_dynamics}
\end{equation}
We seek the square-integrable control that minimizes the control action
$L_T$, defined by
\begin{equation}
\begin{aligned}
    L_T[\boldsymbol{X};\boldsymbol{b}]
    &=\int_0^T\|\boldsymbol{r}(t)\|_2^2\,\mathrm{d}t\\
    &=\int_0^T\|\dot{\boldsymbol{X}}(t)-\boldsymbol{b}(\boldsymbol{X}(t))\|_2^2\,\mathrm{d}t.
\end{aligned}
    \label{eq:streamline_action}
\end{equation}
The action $L_T$ also has a stochastic interpretation. Consider an
uncontrolled tracer subject to weak additive isotropic noise,
\begin{equation}
    \mathrm{d}\boldsymbol{X}_t=\boldsymbol{b}(\boldsymbol{X}_t)\,\mathrm{d}t
    +\sqrt{2\varepsilon}\,\mathrm{d}\boldsymbol{W}_t,
    \label{eq:general_sde}
\end{equation}
where $\boldsymbol{W}_t$ is standard two-dimensional Brownian motion and
$\varepsilon>0$ is the noise intensity. For the noise amplitude
$\sqrt{2\varepsilon}$, the Freidlin--Wentzell rate
functional~\cite{freidlin2012random} is $I_T=L_T/4$. For fixed endpoints
and travel time $T$, the most probable paths in the small-noise limit
therefore also minimize $L_T$.

Existing numerical methods for minimum-action paths optimize a discrete
representation of the trajectory~\cite{e2004minimum,grafke2019numerical}.
Adaptive meshes redistribute path points where greater resolution is
needed~\cite{zhou2008adaptive}, while higher-order and spectral Ritz
methods use polynomial path representations~\cite{wan2011adaptive,kikuchi2020ritz}.
Related approaches on molecular energy landscapes compute minimum-energy
paths using string methods~\cite{e2002string,e2007string} or minimum-action
paths connecting energy minima~\cite{koehl2016minimum}.
Geometric minimum-action methods also optimize over travel time, as in
quasipotential calculations~\cite{heymann2008geometric,kikuchi2020ritz}.

For the fixed-time problem considered here, we discretize the trajectory
on a uniform time grid,
\begin{equation*}
    t_j=j\Delta t,\qquad
    j=0,\ldots,N_t-1,\qquad
    \Delta t=\frac{T}{N_t-1}.
\end{equation*}
Writing the sampled path as
$\mathcal{X}=(\boldsymbol{X}_0,\ldots,\boldsymbol{X}_{N_t-1})$, we approximate
the velocity on each segment by a difference quotient and evaluate the
drift at its midpoint. The resulting discrete action is
\begin{equation}
    \widehat L_T(\mathcal{X};\boldsymbol{b})
    =\Delta t\sum_{j=0}^{N_t-2}
    \left\|
    \frac{\boldsymbol{X}_{j+1}-\boldsymbol{X}_j}{\Delta t}
    -\boldsymbol{b}\!\left(\frac{\boldsymbol{X}_{j+1}+\boldsymbol{X}_j}{2}\right)
    \right\|_2^2.
    \label{eq:discrete_action}
\end{equation}
Equation~\eqref{eq:discrete_action} is used for training, candidate
screening, and local refinement, as well as to evaluate all reported
action values.

\subsection{Forward Operator Architecture}
\label{sec:operator_representation}

The forward operator $\mathcal{G}_{\boldsymbol{\theta}_F}^{F}$ predicts a
controlled trajectory from its initial and terminal positions. With
trainable parameters $\boldsymbol{\theta}_F$ and normalized query time
$s=t/T$, it takes the form
\begin{equation}
    \mathcal{G}_{\boldsymbol{\theta}_F}^{F}:
    (\boldsymbol{X}_0,\boldsymbol{X}_T;s)\longmapsto \boldsymbol{X}^{F}(s),
    \qquad s\in[0,1].
    \label{eq:operator_map}
\end{equation}
Under this change of time variable, the action in
Eq.~\eqref{eq:streamline_action} becomes
\begin{equation}
    L_T[\boldsymbol{X};\boldsymbol{b}]
    =\frac{1}{T}\int_0^1
    \|\partial_s\boldsymbol{X}(s)-T\boldsymbol{b}(\boldsymbol{X}(s))\|_2^2\,\mathrm{d}s.
    \label{eq:normalized_time_action}
\end{equation}
We enforce the endpoint conditions by adding a learned correction to
the straight path:
\begin{equation}
    \boldsymbol{X}^{F}(s)
    =(1-s)\boldsymbol{X}_0+s\boldsymbol{X}_T
    +4s(s-1)\boldsymbol{C}_{\boldsymbol{\theta}_F}^{F}(\boldsymbol{X}_0,\boldsymbol{X}_T;s),
    \label{eq:boundary_parameterization}
\end{equation}
where $\boldsymbol{C}_{\boldsymbol{\theta}_F}^{F}$ is the two-component decoder
output. Its prefactor vanishes at $s=0$ and $s=1$, so both endpoints
remain fixed throughout training without a boundary penalty in the
loss~\cite{lagaris1998artificial,chang2024deepaction}.

For large travel times $T$, optimal paths can wind repeatedly around
the vortices. To represent these oscillations in the trajectory
coordinates, we encode the query time with random Fourier
features~\cite{rahimi2007random,tancik2020fourier}:
\begin{equation}
\begin{aligned}
    \boldsymbol{\gamma}(s)
    &=\left[s,\{\cos(\omega_j s)\}_{j=1}^{m},
    \{\sin(\omega_j s)\}_{j=1}^{m}\right],\\
    \omega_j&\sim\mathcal N\!\left(0,(2\pi\sigma_{\mathrm{RFF}})^2\right),
    \qquad j=1,\ldots,m.
\end{aligned}
\label{eq:rff_time}
\end{equation}
The frequencies are sampled once and held fixed during training;
$\sigma_{\mathrm{RFF}}$ sets their spread.
Figure~\ref{fig:rff_no_rff_comparison} compares the hybrid solutions
with and without this encoding at $T=64$.

\begin{figure*}[t]
    \centering
    \includegraphics[width=0.98\textwidth]{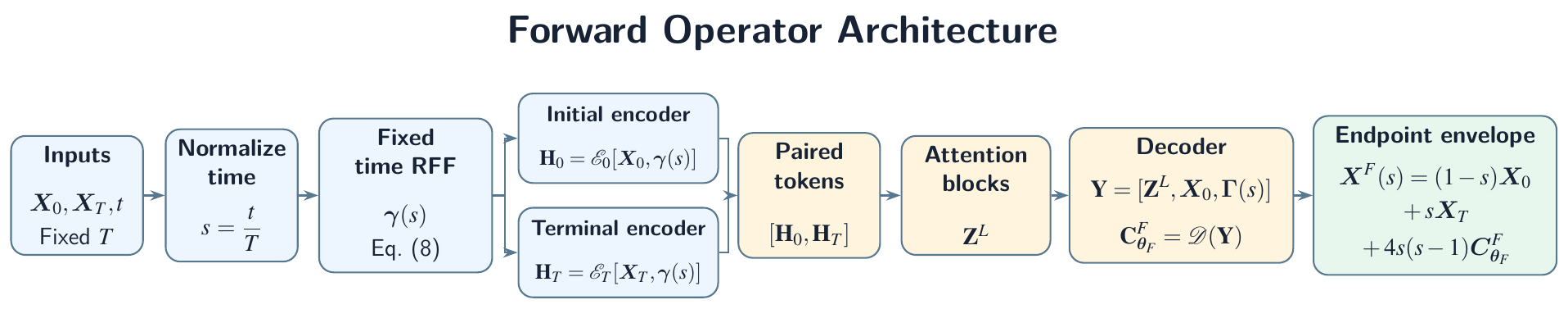}
    \caption{
    Architecture of the forward operator $\mathcal{G}_{\boldsymbol{\theta}_F}^{F}$.
    The reverse operator $\mathcal{G}_{\boldsymbol{\theta}_R}^{R}$ uses the same architecture with
    separately trained parameters. The normalized query time is
    represented by fixed random Fourier features and supplied to two
    independent endpoint encoders. Their outputs form paired tokens that
    are processed by multi-head attention and pointwise feed-forward blocks.
    The decoder produces the nonlinear correction $\boldsymbol{C}_{\boldsymbol{\theta}_F}^{F}$,
    which is inserted into the endpoint-preserving trial function.
    }
    \label{fig:forward_operator_architecture}
\end{figure*}

As shown in Fig.~\ref{fig:forward_operator_architecture}, separate
encoders combine this time embedding with the initial and terminal
coordinates. Their outputs are concatenated into paired tokens and
processed by multi-head attention and pointwise feed-forward
blocks~\cite{vaswani2017attention}. A decoder then produces the
correction $\boldsymbol{C}_{\boldsymbol{\theta}_F}^{F}$ in
Eq.~\eqref{eq:boundary_parameterization}. Appendix~\ref{app:operator_architecture}
gives the layer structure and feature dimensions.

\subsection{Sequential Forward--Reverse Construction}
\label{sec:forward_reverse}

\begin{figure*}[t]
    \centering
    \includegraphics[width=0.98\textwidth]{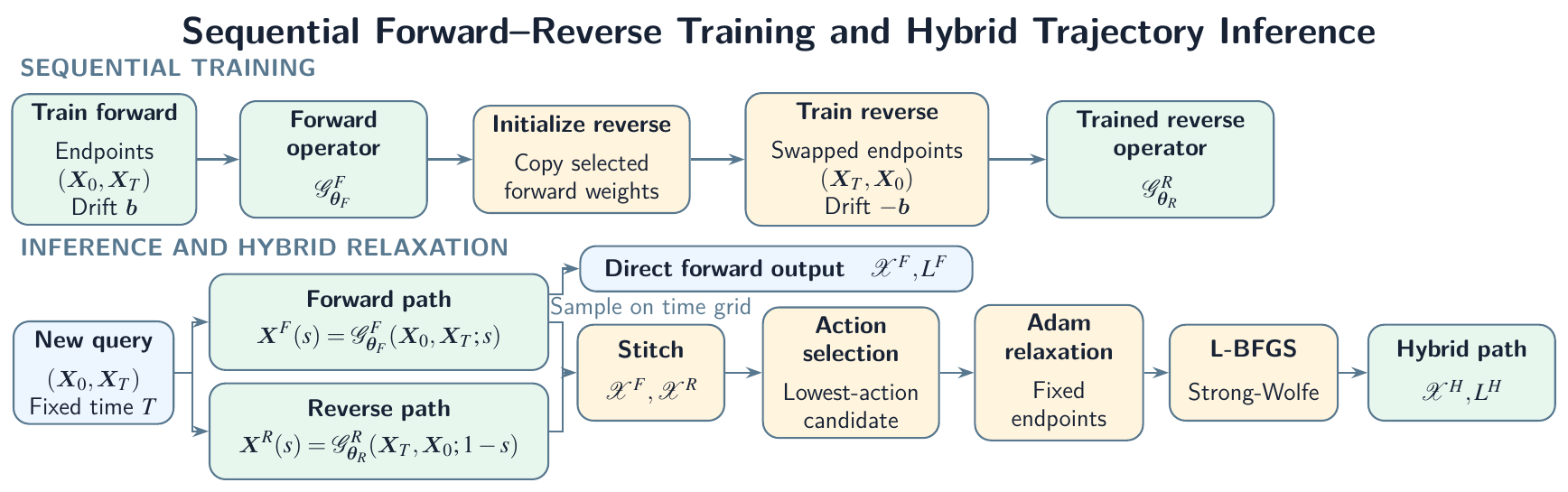}
    \caption{
    Sequential forward--reverse training and hybrid inference. The reverse
    operator is initialized from the selected forward checkpoint and trained
    with exchanged endpoints and reversed drift. At inference, compatible
    segments of $\boldsymbol{X}^F$ and $\boldsymbol{X}^R$ are stitched,
    and the lowest-action candidate is refined using Adam and
    L-BFGS to obtain $\mathcal{X}^H$.
    }
    \label{fig:forward_reverse_hybrid_workflow}
\end{figure*}

At large $T$, paths with different winding patterns can correspond to
competing local minima of the action. We construct a path for local
refinement by stitching an initial segment of the forward prediction
to a terminal segment of the reverse prediction
(Fig.~\ref{fig:forward_reverse_hybrid_workflow}).

For endpoints $(\boldsymbol{X}_0,\boldsymbol{X}_T)$ and drift
$\boldsymbol{b}$, the trained forward operator predicts
\begin{equation}
    \boldsymbol{X}^{F}(s)=\mathcal{G}_{\boldsymbol{\theta}_F}^{F}(\boldsymbol{X}_0,\boldsymbol{X}_T;s).
    \label{eq:forward_path}
\end{equation}
We initialize the reverse operator, which has the same architecture,
from the forward checkpoint with the lowest validation action:
\begin{equation}
    \boldsymbol{\theta}_R^{(0)}=\boldsymbol{\theta}_F^{\mathrm{best}}.
    \label{eq:reverse_initialization}
\end{equation}
Reverse training exchanges the endpoints to
$(\boldsymbol{X}_T,\boldsymbol{X}_0)$ and changes the drift to
$-\boldsymbol{b}$. Reversing the time parameter of its output gives
a second prediction from $\boldsymbol{X}_0$ to $\boldsymbol{X}_T$,
\begin{equation}
    \boldsymbol{X}^{R}(s)=\mathcal{G}_{\boldsymbol{\theta}_R}^{R}(\boldsymbol{X}_T,\boldsymbol{X}_0;1-s).
    \label{eq:reverse_path}
\end{equation}
For a path $\boldsymbol{X}(t)$, $t\in[0,T]$, define the time-reversal
operator by $(\mathcal R\boldsymbol{X})(t)=\boldsymbol{X}(T-t)$.
The two training problems are related by the action identity
$L_T[\mathcal R\boldsymbol{X};-\boldsymbol{b}]=L_T[\boldsymbol{X};\boldsymbol{b}]$.
Both the path velocity and drift change sign under reversal, leaving
the squared control unchanged. Appendix~\ref{app:reverse_training}
derives the continuous and discrete identities.

For each query, we form stitched candidates by joining the two
predictions near the saddle at $(\pi,0)$ between neighboring vortices.
After resampling the candidates on the prescribed time grid, we select
the one with the lowest discrete action. We then optimize the interior
points of this candidate using Adam followed by L-BFGS with a
strong-Wolfe line search~\cite{kingma2015adam,liu1989limited}, while
keeping both endpoints fixed.
The resulting hybrid path $\boldsymbol{X}^H$ has sampled positions
$\mathcal{X}^H=(\boldsymbol{X}_0^H,\ldots,\boldsymbol{X}_{N_t-1}^H)$ and action
\begin{equation}
    L^H=\widehat L_T(\mathcal{X}^H;\boldsymbol{b}).
    \label{eq:hybrid_reported_action}
\end{equation}
Appendix~\ref{app:hybrid_details} provides the stitching and resampling
details. Algorithm~\ref{alg:forward-reverse-hybrid} summarizes the
complete method, including sequential operator training and the
construction and refinement of each hybrid trajectory.

\providecommand{\algstagebreak}{%
  \par\vspace{0.25em}%
  % Stage spacing; the algorithm environment supplies the outer rules.%
  \par\vspace{0.25em}}

\begin{algorithm*}[t]
\caption{Sequential forward--reverse operator learning and hybrid trajectory inference}
\label{alg:forward-reverse-hybrid}
\LinesNotNumbered

\KwIn{Endpoint distributions; fixed travel time $T$; normalized time grid
$\{s_k\}_{k=0}^{N_t-1}$; drift $\boldsymbol{b}$;
training and relaxation parameters.}

\KwOut{Sampled forward path $\mathcal{X}^F$, reverse path $\mathcal{X}^R$, hybrid
path $\mathcal{X}^H$, and the corresponding action values.}

\algstagebreak
\textbf{Stage 1: Forward-operator training}\;
Train $\mathcal{G}_{\boldsymbol{\theta}_F}^{F}(\boldsymbol{X}_0,\boldsymbol{X}_T;s)$ by minimizing the discrete action
over the endpoint curriculum, and retain the checkpoint with the lowest
validation action\;

\algstagebreak
\textbf{Stage 2: Reverse-operator training}\;
Initialize $\boldsymbol{\theta}_R$ from the best forward checkpoint, swap the endpoint
order, train $\mathcal{G}_{\boldsymbol{\theta}_R}^{R}(\boldsymbol{X}_T,\boldsymbol{X}_0;s)$ using the reversed drift
$-\boldsymbol{b}$, and retain the best reverse checkpoint\;

\algstagebreak
\textbf{Stage 3: Forward--reverse inference}\;
For a query endpoint pair $(\boldsymbol{X}_0,\boldsymbol{X}_T)$ and each $s_j$, evaluate
$\boldsymbol{X}_j^F=\mathcal{G}_{\boldsymbol{\theta}_F}^{F}(\boldsymbol{X}_0,\boldsymbol{X}_T;s_j)$ and
$\boldsymbol{X}_j^R=\mathcal{G}_{\boldsymbol{\theta}_R}^{R}(\boldsymbol{X}_T,\boldsymbol{X}_0;1-s_j)$\;
Collect these positions in the sampled paths $\mathcal{X}^F$ and $\mathcal{X}^R$\;

\algstagebreak
\textbf{Stage 4: Hybrid construction and relaxation}\;
Construct candidates by joining compatible portions of $\mathcal{X}^F$ and
$\mathcal{X}^R$; select the candidate with the lowest discrete action and
relax its interior points using Adam followed by L-BFGS while fixing both
endpoints\;

\KwRet{$\mathcal{X}^F$, $\mathcal{X}^R$, and the relaxed hybrid path $\mathcal{X}^H$.}
\end{algorithm*}

\section{Training Strategy}
\label{sec:training}

\subsection{Action-Based Training Objective}

We train each operator by minimizing the discrete action over sampled
endpoint pairs, without requiring reference optimal trajectories.
Direct minimization of variational objectives is also used in the Deep
Ritz method~\cite{e2018deep} and neural methods for mechanical,
molecular, and rare-event
paths~\cite{wang2022leastaction,chang2024deepaction,simonnet2023computing,han2027stringnet}.

For each endpoint pair, we sample the predictions on the normalized time
grid $s_j=j/(N_t-1)$, $j=0,\ldots,N_t-1$. Denote the sampled forward
path by $\mathcal{X}^F_{\boldsymbol{\theta}_F}$ and the raw reverse
path, ordered from $\boldsymbol{X}_T$ to $\boldsymbol{X}_0$, by
$\mathcal{X}^{R,\mathrm{raw}}_{\boldsymbol{\theta}_R}$. Training
minimizes their expected actions:
\begin{align}
    \min_{\boldsymbol{\theta}_F}\quad
    &\mathbb E_{(\boldsymbol{X}_0,\boldsymbol{X}_T)}
    \left[\widehat L_T(\mathcal{X}^F_{\boldsymbol{\theta}_F};\boldsymbol{b})\right],
    \label{eq:forward_action_objective}\\
    \min_{\boldsymbol{\theta}_R}\quad
    &\mathbb E_{(\boldsymbol{X}_0,\boldsymbol{X}_T)}
    \left[\widehat L_T(\mathcal{X}^{R,\mathrm{raw}}_{\boldsymbol{\theta}_R};-\boldsymbol{b})\right].
    \label{eq:reverse_action_objective}
\end{align}
The expectations are estimated by averaging the midpoint action in
Eq.~\eqref{eq:discrete_action} over each batch of endpoint pairs.
We train the forward operator first and then the reverse operator with
Adam, retaining the checkpoint with the lowest validation action for
each. At inference, the reverse prediction is reordered using
Eq.~\eqref{eq:reverse_path} before stitching.

\subsection{Curriculum Learning}

For forward training, we start with terminal positions near $(2\pi,0)$,
the center of the neighboring Stuart vortex, and gradually broaden the
distribution using a curriculum strategy~\cite{bengio2009curriculum}.
Starting in this small neighborhood allows training to focus on the
local dependence of trajectories on the terminal position. The first three
stages draw terminal positions from Gaussians centered at $(2\pi,0)$,
with standard deviations $0.03$, $0.10$, and $0.30$. We then sample
uniformly from nested boxes centered at the same point, with transverse
half-widths $0.60$, $0.90$, $1.20$, $1.50$, $2.00$, and $3.00$.
Table~\ref{tab:curriculum_settings} gives the number of updates at each
stage.
Each batch of eight endpoint pairs combines two anchor samples from the
narrowest Gaussian with six samples from the current curriculum
distribution. This keeps paths ending near the vortex center in the
training objective as the terminal region expands.

\begin{table}[htbp]
    \centering
    \caption{Endpoint-distribution curriculum used for forward training.}
    \label{tab:curriculum_settings}
    \begin{tabular}{clc}
        \toprule
        Stage & Active terminal-state distribution & Updates \\
        \midrule
        1 & Gaussian, $\sigma=0.03$ & 2,500 \\
        2 & Gaussian, $\sigma=0.10$ & 2,500 \\
        3 & Gaussian, $\sigma=0.30$ & 2,500 \\
        4 & nested uniform box, $y_{\max}=0.60$ & 2,500 \\
        5 & nested uniform box, $y_{\max}=0.90$ & 2,500 \\
        6 & nested uniform box, $y_{\max}=1.20$ & 2,500 \\
        7 & nested uniform box, $y_{\max}=1.50$ & 2,500 \\
        8 & nested uniform box, $y_{\max}=2.00$ & 4,000 \\
        9 & full box, $y_{\max}=3.00$ & 8,000 \\
        \bottomrule
    \end{tabular}
\end{table}

\section{Numerical Results}
\label{sec:results}

\subsection{Stuart Flow and Numerical Settings}

We use the Stuart flow~\cite{stuart1967finite},
an exact steady Euler solution describing a periodic row of vortices in
a shear layer. Coherent vortices are important to fluid transport and
entrainment, as illustrated by free jets~\cite{grinstein2001vortex}.
The Stuart flow lets us examine how circulation assists tracer motion
within a vortex and how control allows it to reach a neighboring one.
Its nondimensional stream function is
\begin{equation}
    \psi(x,y)=\log\!\left(\cosh y-\eta\cos x\right),
    \qquad 0<\eta<1.
    \label{eq:washboard_streamfunction}
\end{equation}
The velocity field is related to $\psi$ by
\begin{equation}
    \boldsymbol{b}=\mathbf{J}\nabla\psi,
    \qquad
    \mathbf{J}=\begin{pmatrix}0&1\\-1&0\end{pmatrix},
    \label{eq:washboard_velocity_definition}
\end{equation}
where $\mathbf{J}$ is the clockwise $\pi/2$ rotation matrix. For the
Stuart flow, this gives
\begin{equation}
    \boldsymbol{b}(x,y)=\left(
    \frac{\sinh y}{\cosh y-\eta\cos x},
    -\frac{\eta\sin x}{\cosh y-\eta\cos x}
    \right).
    \label{eq:washboard_velocity}
\end{equation}

We set $\eta=0.5$ throughout the experiments. The closed streamlines
around each vortex confine an uncontrolled tracer within its initial
recirculating region. To reach a neighboring vortex, control must carry
the tracer across these streamlines (Appendix~\ref{app:action_details}).
Longer travel times allow repeated circulation around the vortices,
with competing winding routes that can have very different actions.
Finding a low-action path therefore remains a challenging nonconvex
problem even in this steady flow. Using the analytical expression for
the Stuart flow, we also derive a short-time expansion of the optimal
path length, providing a theoretical check on the numerical results
(Appendix~\ref{app:short_time_length}). The action-based learning
formulation can be used for other prescribed smooth, steady
two-dimensional flows, with the operators trained for the chosen flow.

We train a separate forward--reverse operator pair for each travel time,
using the network parameters and time grids in
Table~\ref{tab:time_dependent_settings}. Each grid has at least $101$
points; we use $129$ at $T=32$ and $257$ at $T=64$ to keep
$\Delta t=T/(N_t-1)\leq0.25$.
All networks use two attention blocks with four heads per block and GELU
activations. Both operators are trained with Adam at a learning rate
of $10^{-4}$.
Reverse training uses at most $10{,}000$ updates, with each batch
containing four anchor samples and four samples from the full
distribution used at the final stage of the forward curriculum.
We evaluate the validation action every $50$ updates and stop after
$20$ checks without improvement.
% Training random seed: 999. No dropout, gradient clipping, or stochastic path exploration.

For local refinement, we use $1{,}000$ Adam updates at a learning rate
of $3\times10^{-3}$ and check the action every $20$ updates. L-BFGS
then runs for at most $250$ iterations, with a learning rate of $1$
and a history size of $50$. The numerical baseline uses the same
local solvers with the initial paths described in
Appendix~\ref{sec:numerical_baseline}.
At each travel time, we evaluate the forward operator, hybrid solver,
and numerical baseline on a test set of eight fixed endpoint pairs.
The trajectory plots show two representative endpoint pairs: a symmetric
pair at neighboring vortex centers and a non-symmetric pair.
Mean online runtimes are computed over all eight test pairs.

\begin{table}[htbp]
    \centering
    \caption{Time-dependent network and discretization settings.}
    \label{tab:time_dependent_settings}
    \begin{tabular}{ccccc}
        \toprule
        $T$ & $N_t$ & hidden width $h$ & RFF modes $m$
        & $\sigma_{\mathrm{RFF}}$ \\
        \midrule
        $0.01$ & 101 & 16 & 2 & 1 \\
        $0.1$  & 101 & 16 & 2 & 1 \\
        $1$    & 101 & 16 & 2 & 1 \\
        $2$    & 101 & 16 & 2 & 1 \\
        $4$    & 101 & 16 & 2 & 1 \\
        $8$    & 101 & 16 & 2 & 1 \\
        $16$   & 101 & 16 & 2 & 1 \\
        $32$   & 129 & 64 & 8 & 2 \\
        $64$   & 257 & 64 & 16 & 4 \\
        \bottomrule
    \end{tabular}
\end{table}

\subsection{Predicted Trajectories}

\begin{figure*}[t]
    \centering
    \includegraphics[width=0.96\textwidth]{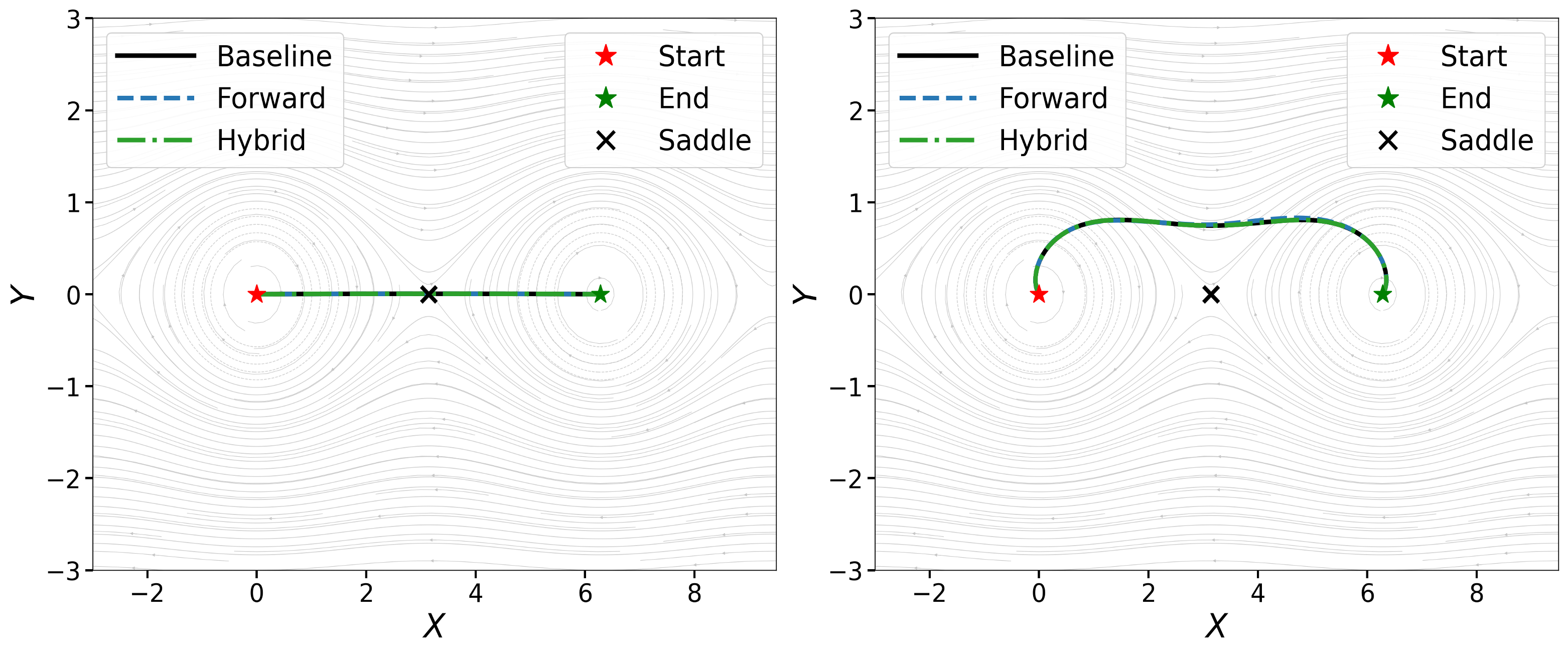}
    \caption{Paths between the vortex centers $\boldsymbol{X}_0=(0,0)$ and $\boldsymbol{X}_T=(2\pi,0)$
at $T=0.01$ (left) and $T=8$ (right). Black solid: numerical reference;
blue dashed: forward prediction; green dash-dotted: hybrid solution.
The same line conventions are used in Figs.~\ref{fig:symm2}--\ref{fig:nonsymm2}.}
    \label{fig:symm1}
\end{figure*}

\begin{figure*}[t]
    \centering
    \includegraphics[width=0.96\textwidth]{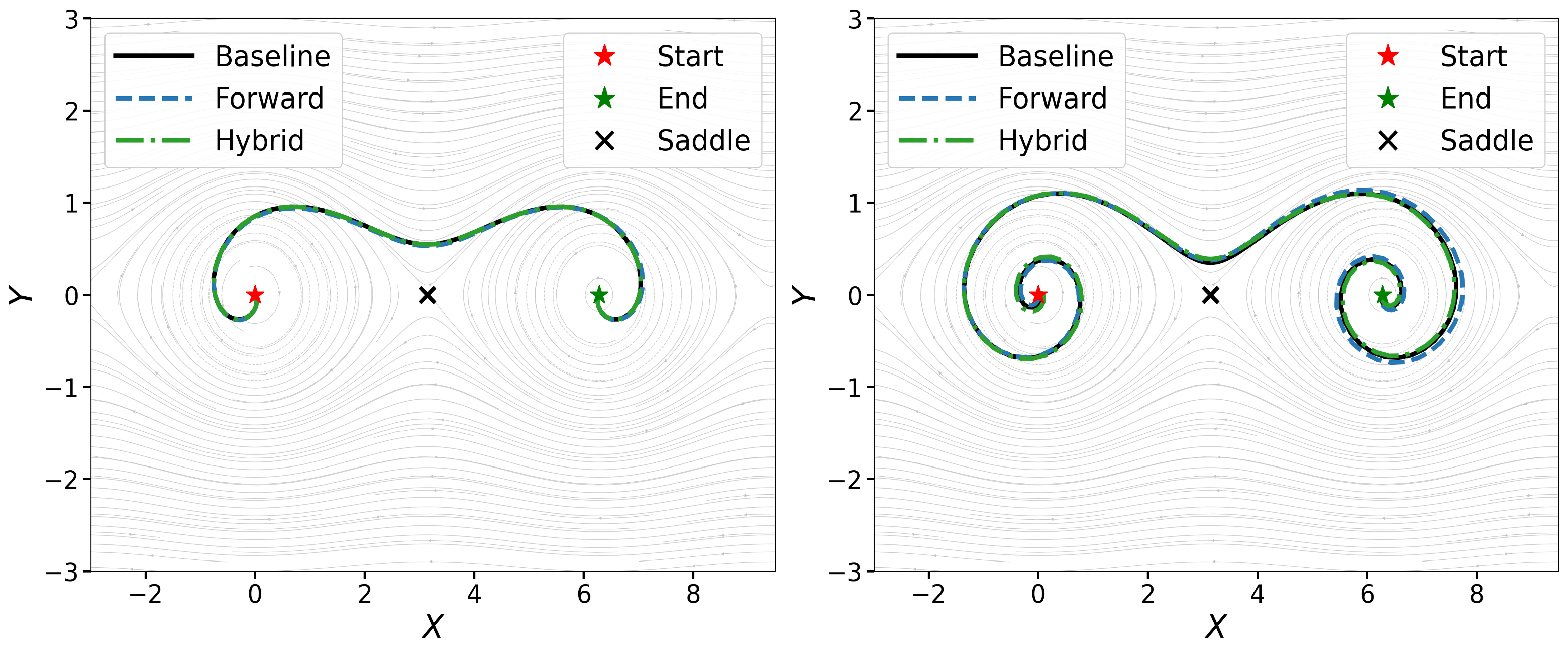}
    \caption{Paths between neighboring vortex centers at $T=16$ (left)
and $T=32$ (right), showing the additional winding at longer travel
times. Line conventions follow Fig.~\ref{fig:symm1}.}
    \label{fig:symm2}
\end{figure*}

For each endpoint pair and travel time, we use the lowest-action path
obtained by the numerical baseline as the reference. We compare the
forward and hybrid solutions with this reference in both path geometry
and action, computing all action values with
Eq.~\eqref{eq:discrete_action}. We begin with the symmetric pair at
neighboring vortex centers,
\begin{equation}
    \boldsymbol{X}_0=(0,0),\qquad \boldsymbol{X}_T=(2\pi,0).
    \label{eq:reference_endpoints}
\end{equation}
These endpoints are related by point symmetry about the saddle $(\pi,0)$.
At $T=0.01$, all three paths are nearly straight and almost coincide
[Fig.~\ref{fig:symm1}(left)]. Their actions all round to $3947.82$,
consistent with the drift-free scale
$|\boldsymbol{X}_T-\boldsymbol{X}_0|^2/T$. With more time available, the
paths bend around the vortices, as seen at $T=8$ in
Fig.~\ref{fig:symm1}(right). The forward path remains close to the
reference, while the hybrid and reference actions both round to
$2.316418$ at six decimal places
(Table~\ref{tab:sample0_action_length}). Further increases in $T$ allow
additional turns around the vortices (Fig.~\ref{fig:symm2}). The three
paths are still visually close at $T=16$, but the forward prediction
departs noticeably from the reference at $T=32$. The hybrid solver
reduces the action difference at both travel times
(Table~\ref{tab:sample0_action_length}).

\begin{table*}[t]
\centering
\caption{
Action values and geometric lengths for paths between neighboring vortex
centers. The forward and hybrid results are compared with the multistart
baseline at each travel time $T$.
}
\label{tab:sample0_action_length}
\small
\setlength{\tabcolsep}{4.5pt}
\begin{tabular}{c ccc c ccc}
\toprule
& \multicolumn{3}{c}{Action versus $T$}
& & \multicolumn{3}{c}{Geometric length versus $T$} \\
\cmidrule(lr){2-4}
\cmidrule(lr){6-8}
$T$
& Forward
& Hybrid
& Baseline
& $T$
& Forward
& Hybrid
& Baseline \\
\midrule
0.01
& 3947.822694 & 3947.822521 & 3947.822521
& 0.01 & 6.283201 & 6.283202 & 6.283202 \\

0.1
& 394.590114 & 394.589903 & 394.589903
& 0.1 & 6.284791 & 6.284851 & 6.284851 \\

1
& 37.765809 & 37.765220 & 37.765220
& 1 & 6.406504 & 6.408930 & 6.408936 \\

2
& 17.047051 & 17.046065 & 17.046065
& 2 & 6.601500 & 6.604380 & 6.604379 \\

4
& 6.598443 & 6.595736 & 6.595736
& 4 & 6.905620 & 6.900254 & 6.900254 \\

8
& 2.318070 & 2.316418 & 2.316418
& 8 & 7.298563 & 7.290199 & 7.290186 \\

16
& 0.940095 & 0.934245 & 0.934245
& 16 & 11.006353 & 10.949940 & 10.949991 \\

32
& 0.428862 & 0.421656 & 0.420824
& 32 & 20.249483 & 19.950616 & 19.807907 \\

64
& 0.289155 & 0.264686 & 0.204325
& 64 & 40.262933 & 37.339809 & 37.512245 \\
\bottomrule
\end{tabular}
\end{table*}

\begin{figure*}[t]
    \centering
    \includegraphics[width=0.96\textwidth]{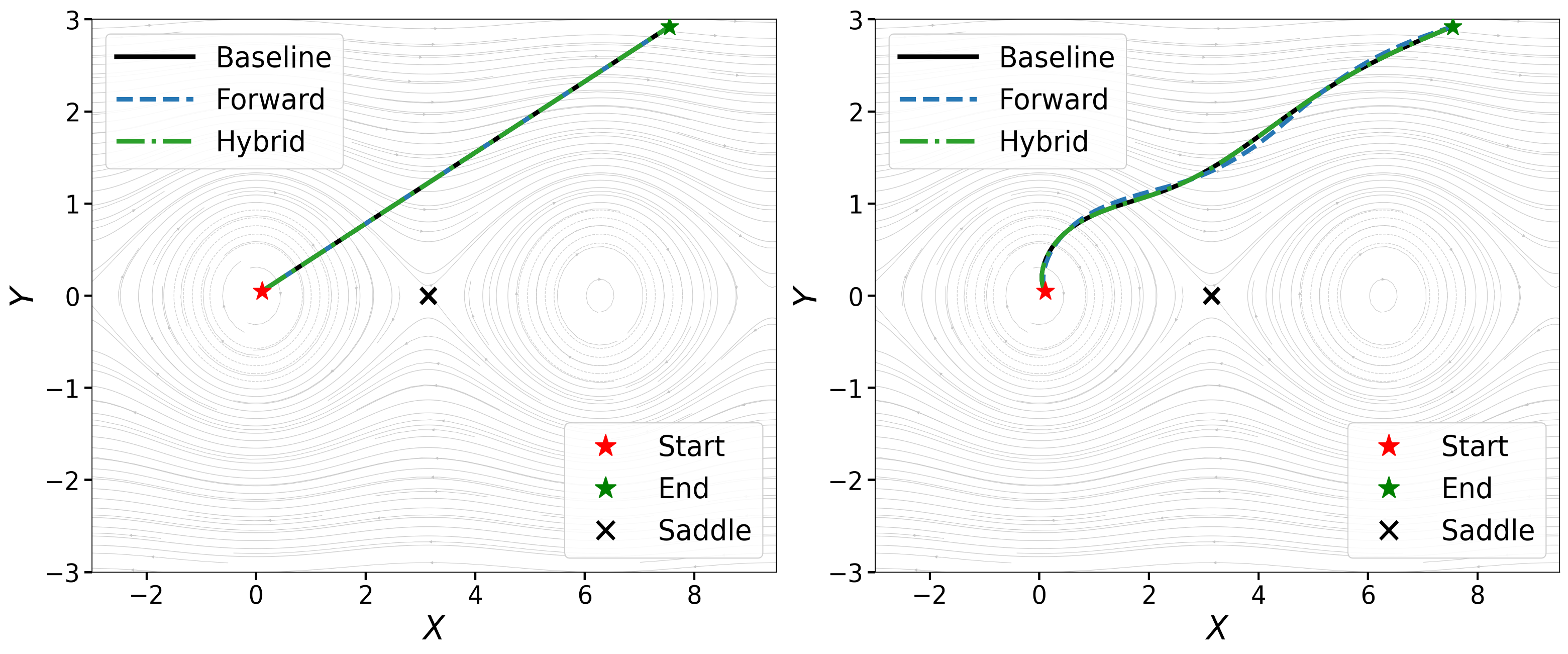}
    \caption{Paths for a representative pair of non-symmetric endpoints at
$T=0.01$ (left) and $T=8$ (right), using the line conventions of
Fig.~\ref{fig:symm1}.}
    \label{fig:nonsymm1}
\end{figure*}

We next consider non-symmetric endpoint pairs, with the initial position
sampled near $(0,0)$ and the terminal coordinates drawn from
\begin{equation}
    X_{T,x}\sim\mathcal U[1.5\pi,2.5\pi],
    \qquad X_{T,y}\sim\mathcal U[-3,3].
\end{equation}
For the representative pair in Fig.~\ref{fig:nonsymm1}, the short-time
paths are again nearly straight, with all three actions rounding to
$6353.83$. At $T=8$, the hybrid and reference actions both round to
$1.94267$ at five decimal places, compared with $2.02125$ for the
forward prediction.

\begin{figure*}[t]
    \centering
    \includegraphics[width=0.96\textwidth]{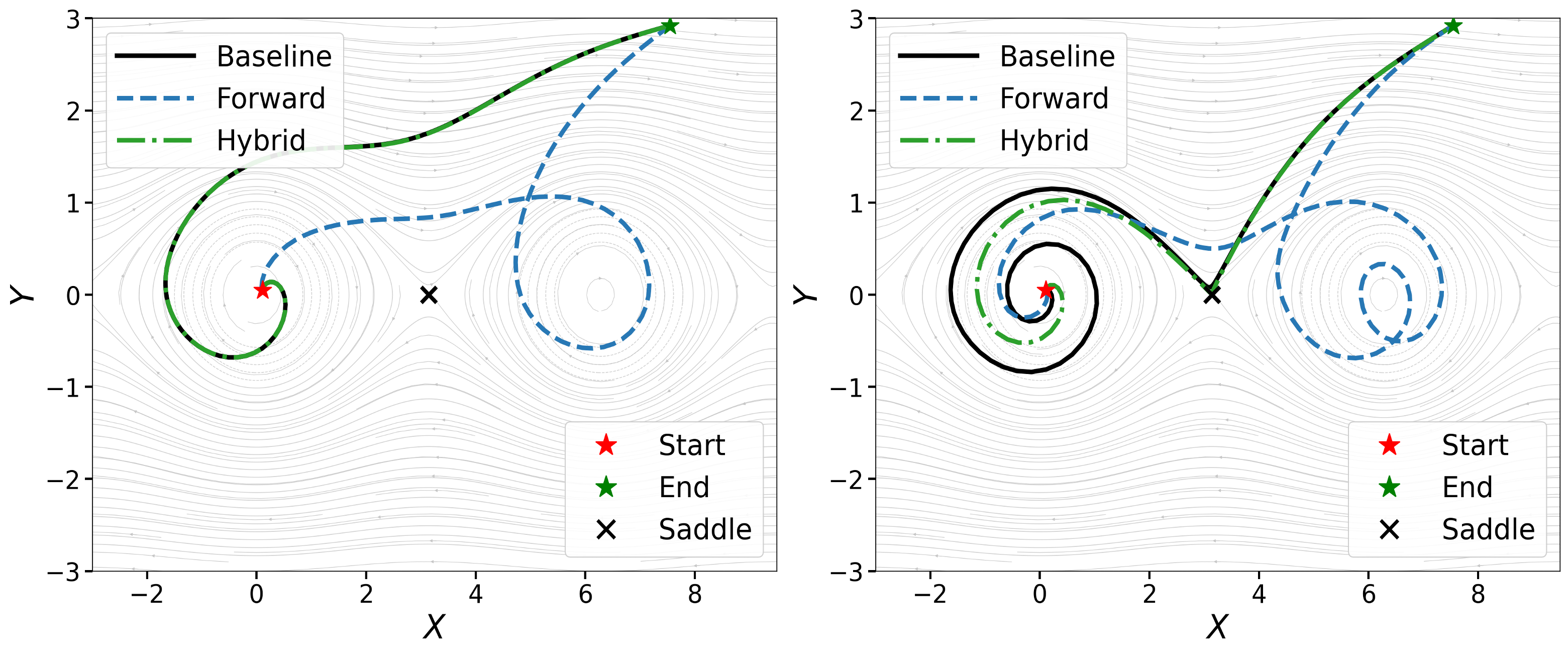}
    \caption{Paths for the same non-symmetric endpoint pair at $T=16$ (left)
and $T=32$ (right). The hybrid solution has a lower action and a winding
pattern closer to the reference than the forward prediction. Line conventions
follow Fig.~\ref{fig:symm1}.}
    \label{fig:nonsymm2}
\end{figure*}

The long-time cases show larger differences in both route and action
(Fig.~\ref{fig:nonsymm2}). At $T=16$, the forward path winds differently
around the vortex near the terminal position, with an action of
$3.36169$ compared with the reference value $0.787006$. The hybrid path
recovers the main winding pattern of the reference and has an action
of $0.787013$. At $T=32$, the hybrid action is $1.04601$, below the
forward value of $2.23876$ but above the reference value of
$0.918271$. The hybrid action is therefore $13.9\%$ higher, a larger
difference than for the center-to-center path at the same travel time.
The hybrid path nevertheless follows the overall winding pattern of the
reference, whereas the forward prediction makes additional turns around
the vortex near the terminal position.
These cases illustrate how the choice among competing winding routes
complicates the long-time optimization. Further examples at $T=64$
are given in Appendix~\ref{app:long_time_examples}.

\subsection{Control Cost, Path Length, and Computational Efficiency}

\begin{figure*}[t]
    \centering
    \includegraphics[width=0.96\textwidth]{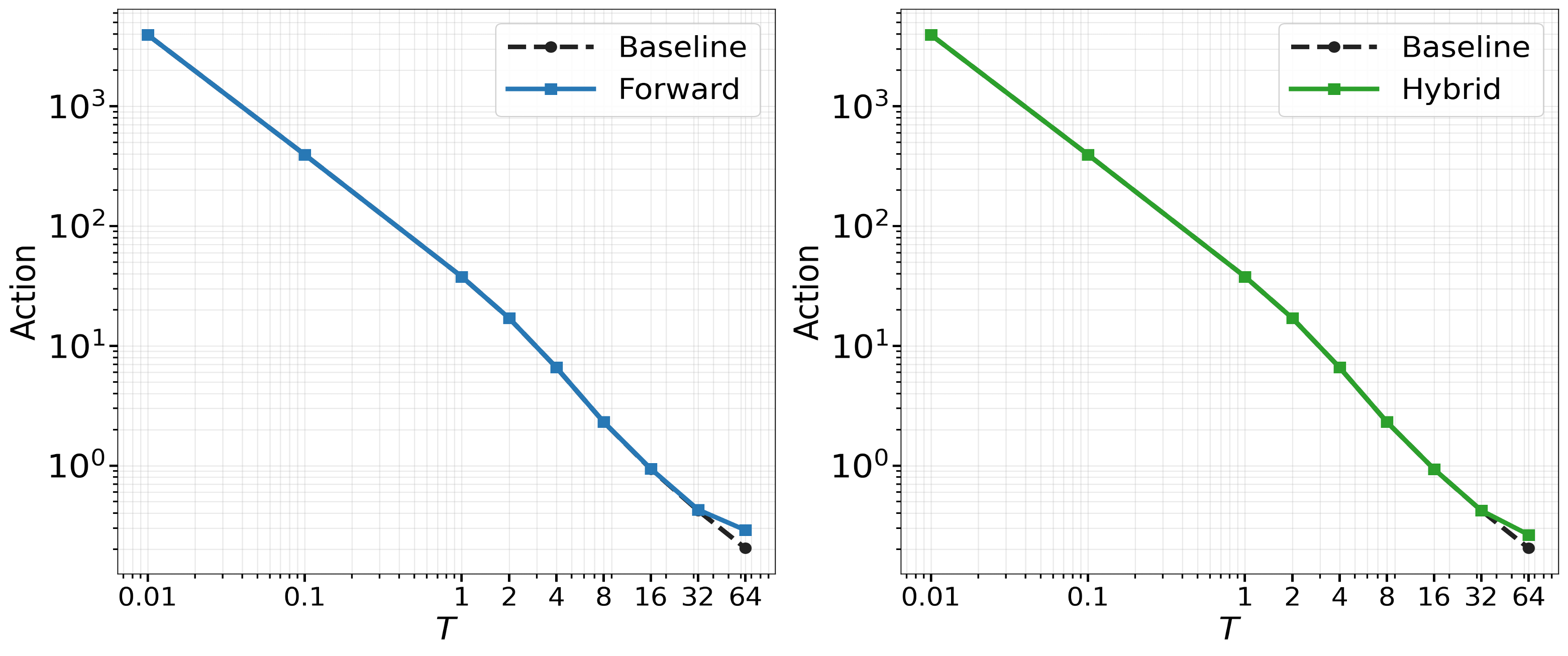}
    \caption{
    Action as a function of travel time for paths between the neighboring
    vortex centers $\boldsymbol{X}_0=(0,0)$ and $\boldsymbol{X}_T=(2\pi,0)$. The forward prediction
    (left) and hybrid solution (right) are compared with the numerical
    reference.
    }
    \label{fig:symm1_action}
\end{figure*}

\begin{figure*}[t]
    \centering
    \includegraphics[width=0.78\textwidth]{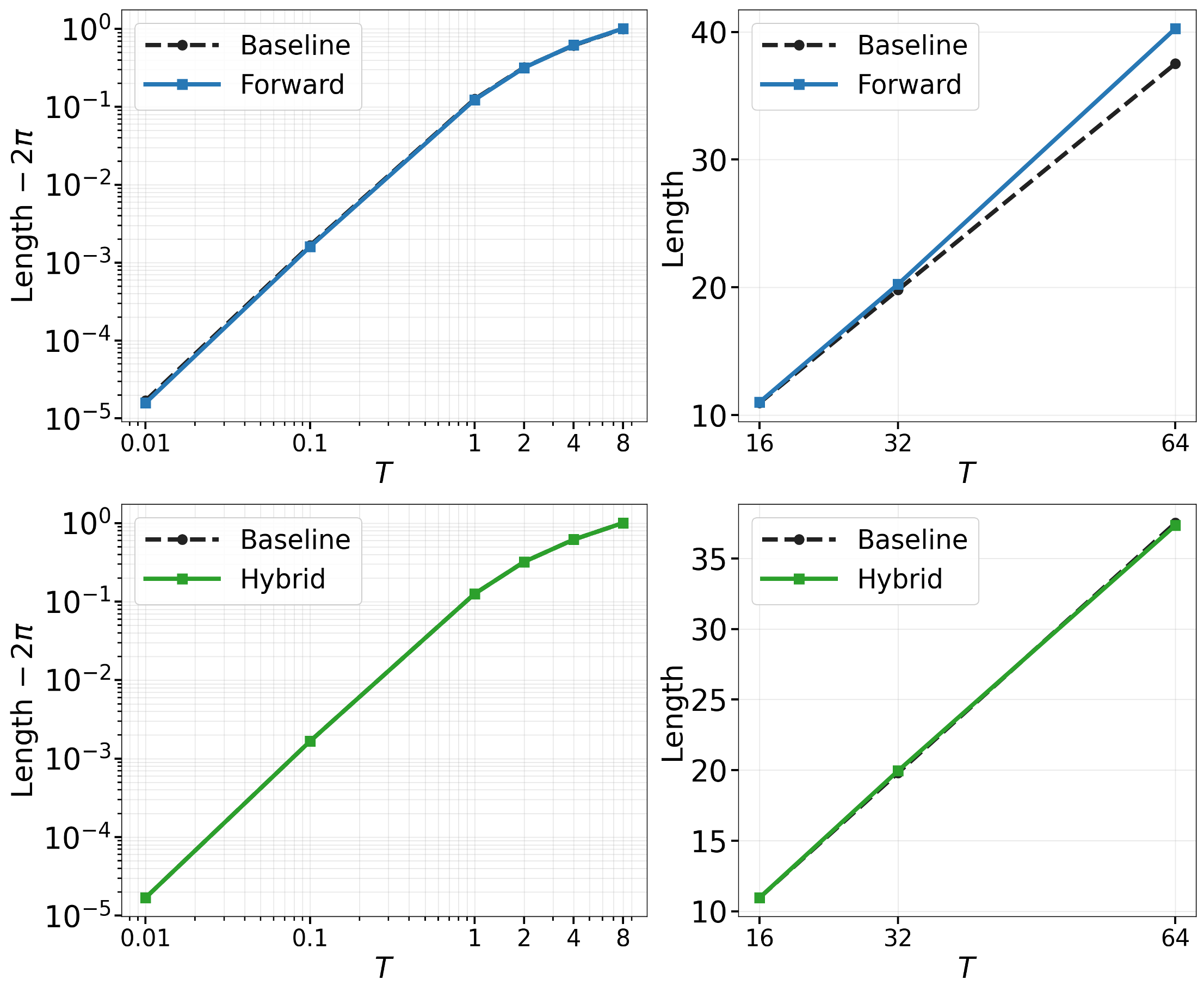}
    \caption{
    Geometric path length as a function of travel time for the same
    vortex-center endpoints. The forward prediction (top row) and hybrid
    solution (bottom row) are compared with the numerical reference.
    }
    \label{fig:symm1_len}
\end{figure*}

To quantify the geometric changes in the paths, we measure the length
of a sampled trajectory $\mathcal{X}$ by summing its segment lengths,
\begin{equation}
    \ell(\mathcal{X})=\sum_{j=0}^{N_t-2}\|\boldsymbol{X}_{j+1}-\boldsymbol{X}_j\|_2.
    \label{eq:polygonal_length}
\end{equation}
For paths between neighboring vortex centers, the length increases
with $T$ over $T\in[0.01,64]$, even as the action decreases
(Figs.~\ref{fig:symm1_action} and~\ref{fig:symm1_len},
Table~\ref{tab:sample0_action_length}). The cost depends on the tracer's
velocity relative to the fluid, so additional distance traveled with
the circulation need not require more control.

The initial increase in length can be understood from a short-time
expansion of the continuous minimum-action path about the straight
chord between the vortex centers. This gives
\begin{equation}
\begin{aligned}
    \ell(T)&=2\pi+a_{\ell}(\eta)T^2+O(T^4),\\
    a_{\ell}(0.5)&\simeq0.167225692,
\end{aligned}
    \label{eq:short_length_main}
\end{equation}
as $T\to0$ at fixed $\eta$ (Appendix~\ref{app:short_time_length}).
The straight chord gives the leading action $4\pi^2/T$. The first
correction bends the path into $y>0$ at order $T$, where the horizontal
flow helps the tracer approach its destination. Because the straight
chord has zero first variation of length at fixed endpoints,
this transverse deflection increases the length only at
order $T^2$. The resulting quadratic approximation agrees with the
numerical reference lengths at the two shortest travel times
(Table~\ref{tab:short_time_length}).

\begin{table}[t]
    \centering
    \caption{Short-time prediction of the center-to-center path length
    at $\eta=0.5$. The quadratic approximation uses
    Eq.~\eqref{eq:short_length_main}; the numerical values are taken
    from Table~\ref{tab:sample0_action_length}.}
    \label{tab:short_time_length}
    \begin{tabular}{ccc}
        \toprule
        $T$ & Quadratic approximation & Numerical reference \\
        \midrule
        $0.01$ & $6.283202030$ & $6.283202$ \\
        $0.1$  & $6.284857564$ & $6.284851$ \\
        \bottomrule
    \end{tabular}
\end{table}

At longer travel times, the nearly linear increase in
length in Fig.~\ref{fig:symm1_len} suggests that extra time allows more
circulation around the vortices. If the average circulation speed
changes little, this motion adds distance at a roughly constant rate.
The extra time can also allow more gradual motion across streamlines,
helping to reduce the control cost.

Similar path lengths, however, can still correspond to
appreciably different control costs. At $T=64$, the hybrid and reference
lengths are $37.339809$ and $37.512245$, whereas their actions are
$0.264686$ and $0.204325$. The hybrid solver improves on the forward
action of $0.289155$, but its action remains $29.5\%$ above the
reference. Path length alone therefore does not measure the quality of
a control solution.

The hybrid solver requires only one local optimization per query,
starting from a selected stitched path. In comparison, the baseline
screens $217$ geometric candidates and independently optimizes the
eight candidates with the lowest initial action values. Table~\ref{tab:inference_time} reports the online
runtimes for the two representative pairs and the mean over all eight
test pairs. Direct forward prediction takes
$2.5$--$3.4$ ms on average. Including reverse prediction, stitching, and
local refinement raises the mean hybrid runtime to $5.3$--$7.7$ s,
compared with $54.8$--$63.7$ s for the baseline. Thus, the ratio of
baseline to hybrid mean runtime ranges from $8.2$ to $11.4$ over the
tested travel times. A comparison with straight-line initialization in
Appendix~\ref{sec:straight_line_numerical} further illustrates the benefit
of the hybrid initialization: with the same local optimization procedure,
the stitched paths yield lower final actions for two endpoint pairs.

\begin{table*}[t]
\centering
\caption{
Online wall-clock times for forward prediction, the complete hybrid
procedure, and the multistart baseline. Results are given for
the center-to-center pair, a non-symmetric pair, and the mean over eight
fixed test pairs. All times are in seconds.
}
\label{tab:inference_time}
\small
\setlength{\tabcolsep}{3.5pt}
\begin{tabular}{c ccc ccc ccc}
\toprule
& \multicolumn{3}{c}{symmetric}
& \multicolumn{3}{c}{asymmetric}
& \multicolumn{3}{c}{Eight-sample mean} \\
\cmidrule(lr){2-4}
\cmidrule(lr){5-7}
\cmidrule(lr){8-10}
$T$
& Fwd. & Hyb. & Baseline
& Fwd. & Hyb. & Baseline
& Fwd. & Hyb. & Baseline \\
\midrule
0.01
& 0.00291 & 5.99055 & 56.84240
& 0.00255 & 6.03825 & 60.71104
& 0.00253 & 5.25634 & 54.79891 \\

0.1
& 0.00279 & 5.52065 & 62.71224
& 0.00261 & 5.58687 & 62.99759
& 0.00260 & 5.68549 & 62.68376 \\

1
& 0.00289 & 5.71581 & 62.87943
& 0.00262 & 6.03723 & 62.62766
& 0.00263 & 5.54263 & 62.58653 \\

2
& 0.00282 & 4.07142 & 55.36572
& 0.00269 & 5.87223 & 59.91630
& 0.00264 & 5.56544 & 61.38675 \\

4
& 0.00279 & 5.27039 & 62.96015
& 0.00258 & 5.82515 & 62.65783
& 0.00256 & 5.54354 & 63.33645 \\

8
& 0.00291 & 5.98513 & 62.51696
& 0.00260 & 6.56531 & 63.81090
& 0.00274 & 6.04936 & 63.68981 \\

16
& 0.00269 & 6.66558 & 63.78494
& 0.00259 & 7.44272 & 63.22901
& 0.00264 & 6.61016 & 63.44951 \\

32
& 0.00244 & 4.47578 & 53.97640
& 0.00258 & 6.47992 & 63.09090
& 0.00261 & 6.73947 & 61.74278 \\

64
& 0.00581 & 9.15251 & 62.68208
& 0.00397 & 7.51497 & 63.21024
& 0.00340 & 7.73156 & 63.06373 \\
\bottomrule
\end{tabular}

\vspace{0.4em}
\begin{minipage}{0.96\textwidth}
\footnotesize
\textit{Note:}
Fwd.\ denotes a forward-only operator evaluation.
Hyb.\ denotes the complete hybrid procedure, including forward and reverse
operator evaluations, path stitching, and Adam--L-BFGS relaxation.
Baseline denotes candidate screening followed by multistart optimization.
\end{minipage}
\end{table*}

\begin{figure*}[tp]
    \centering
    \includegraphics[width=0.74\textwidth,height=0.79\textheight,keepaspectratio]{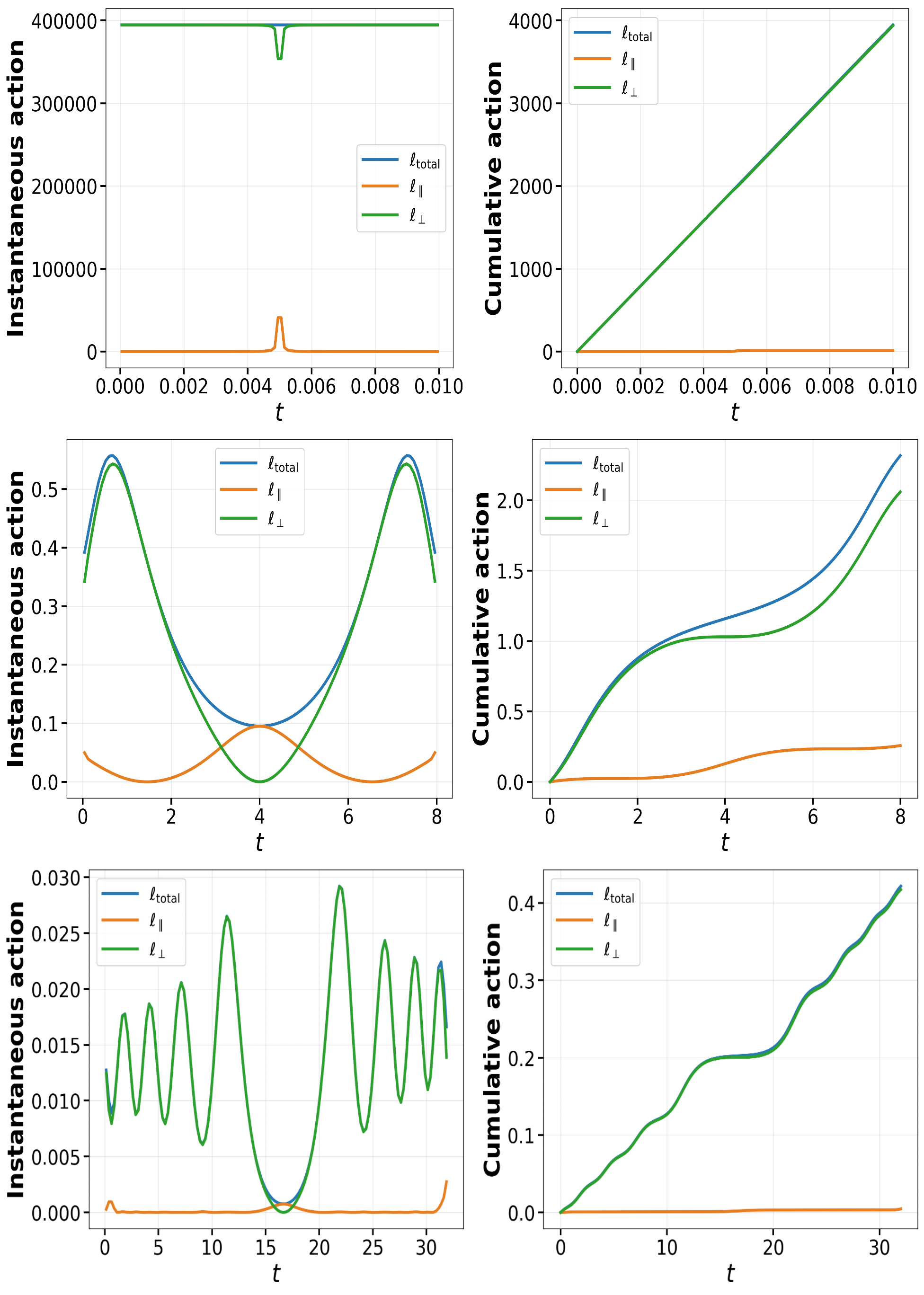}
    \caption{Control-cost decomposition for the hybrid paths between
    neighboring vortex centers at $T=0.01$, $8$, and $32$ (top to bottom).
    The total cost is decomposed into contributions along and normal to
    the local flow. Final values are given in
    Eq.~\eqref{eq:hybrid_cost_values}.}
    \label{fig:hybrid_decomp}
\end{figure*}

\subsection{Control Along and Across Streamlines}
\label{sec:control_decomposition}

To examine how the required control changes with travel time, we
separate the cost of moving across streamlines from that of changing
the tracer's velocity along them. Where
$|\boldsymbol{b}(\boldsymbol{X})|>0$, we project $\boldsymbol{r}$ onto the
unit flow direction $\boldsymbol{e}_b$ and its normal:
\begin{equation}
\begin{aligned}
    \boldsymbol{e}_b&=\frac{\boldsymbol{b}(\boldsymbol{X})}{|\boldsymbol{b}(\boldsymbol{X})|},\\
    \boldsymbol{r}_{\parallel}&=(\boldsymbol{r}\cdot \boldsymbol{e}_b)\boldsymbol{e}_b,
    \qquad \boldsymbol{r}_{\perp}=\boldsymbol{r}-\boldsymbol{r}_{\parallel}.
\end{aligned}
    \label{eq:control_projection}
\end{equation}
Integrating the squared magnitudes of these components gives the two
contributions to the action,
\begin{equation}
\begin{aligned}
    L_{\parallel}&=\int_0^T|\boldsymbol{r}_{\parallel}(t)|^2\,\mathrm{d}t,
    \qquad
    L_{\perp}=\int_0^T|\boldsymbol{r}_{\perp}(t)|^2\,\mathrm{d}t,\\
    L_{\mathrm{total}}&=L_{\parallel}+L_{\perp}=L_T[\boldsymbol{X};\boldsymbol{b}].
\end{aligned}
    \label{eq:control_cost_split}
\end{equation}
Clearly, these integrals are unaffected by isolated stagnation-point crossings,
and waiting at a stagnation point incurs no control cost.

The stream function makes the role of the normal component explicit.
Since the background flow is tangent to the level sets of $\psi$, only
the normal control changes $\psi$ along a path
(Appendix~\ref{app:action_details}):
\begin{equation}
    \frac{\mathrm d}{\mathrm dt}\psi(\boldsymbol{X}(t))
    =\nabla\psi(\boldsymbol{X}(t))\cdot \boldsymbol{r}_{\perp}(t).
    \label{eq:controlled_streamfunction_rate}
\end{equation}
The squared magnitude of the along-flow control measures the mismatch
between the tracer's velocity along the streamline and the local fluid
speed:
\begin{equation}
    |\boldsymbol{r}_{\parallel}|^2
    =(\dot{\boldsymbol{X}}\cdot \boldsymbol{e}_b-|\boldsymbol{b}|)^2.
    \label{eq:along_flow_mismatch}
\end{equation}

For the computed paths, we use the same segment midpoints as in the
discrete action, Eq.~\eqref{eq:discrete_action}. With
$\boldsymbol{b}_j=\boldsymbol{b}((\boldsymbol{X}_{j+1}+\boldsymbol{X}_j)/2)$,
the segment control and unit flow direction are
\begin{equation}
    \boldsymbol{r}_j=\frac{\boldsymbol{X}_{j+1}-\boldsymbol{X}_j}{\Delta t}
    -\boldsymbol{b}_j,
    \qquad
    \boldsymbol{e}_j=\frac{\boldsymbol{b}_j}{|\boldsymbol{b}_j|},
    \label{eq:discrete_control_samples}
\end{equation}
for $j=0,\ldots,N_t-2$ where $\boldsymbol{b}_j\ne0$. The resulting
component costs are
\begin{equation}
\begin{aligned}
    \widehat L_{\parallel}
    &=\Delta t\sum_{j=0}^{N_t-2}
    (\boldsymbol{r}_j\cdot\boldsymbol{e}_j)^2,\\
    \widehat L_{\perp}
    &=\Delta t\sum_{j=0}^{N_t-2}
    \left|\boldsymbol{r}_j-(\boldsymbol{r}_j\cdot\boldsymbol{e}_j)
    \boldsymbol{e}_j\right|^2.
\end{aligned}
    \label{eq:discrete_control_cost_split}
\end{equation}
Orthogonality at each midpoint ensures that the two costs sum to the
discrete action:
\begin{equation}
    \widehat L_{\parallel}+\widehat L_{\perp}
    =\widehat L_T(\mathcal{X};\boldsymbol{b}).
    \label{eq:discrete_control_cost_identity}
\end{equation}

Figure~\ref{fig:hybrid_decomp} shows the control costs along the hybrid
paths between neighboring vortex centers. At $T=0.01$, rapid motion
across the vortex circulation requires a large normal control throughout
most of the journey. For $T=8$ and $32$, the small normal contribution
midway through the journey is consistent with motion along the local
flow between the vortices. The larger normal costs on either side
reflect motion across streamlines as the tracer moves away from the
first vortex center and toward the second. The integrated costs are
\begin{equation}
\begin{array}{c|rrr}
 T & \widehat L_T & \widehat L_{\parallel} & \widehat L_{\perp}\\ \hline
 0.01 & 3947.82 & 10.2621 & 3937.56\\
 8 & 2.31642 & 0.257724 & 2.05869\\
 32 & 0.421656 & 0.00458013 & 0.417076
\end{array}
    \label{eq:hybrid_cost_values}
\end{equation}
Most of the control cost is spent crossing streamlines. Although the
paths make more turns around the vortices as $T$ increases, the fraction
spent along streamlines first rises from $0.26\%$ at $T=0.01$ to
$11.13\%$ at $T=8$, then falls to $1.09\%$ at $T=32$. Both component
costs decrease, but at different relative rates: the normal cost falls
faster from $T=0.01$ to $T=8$, while the along-streamline cost falls
faster from $T=8$ to $T=32$. The reference paths show the same trend
(Appendix~\ref{app:baseline_decomposition}). This nonmonotonic fraction
suggests a changing balance between crossing streamlines and adjusting
velocity to meet the prescribed arrival time.

\section{Conclusion}
\label{sec:conclusion}

We have developed an action-informed operator-learning method for
repeated optimal control queries in steady vortical flow. For a
prescribed travel time, the forward operator is trained to minimize the
control action and predicts paths for varying initial and terminal
positions, with both endpoints enforced exactly. For the more challenging
long-time problems, the hybrid solver combines predictions from
sequentially trained forward and reverse operators through stitching
and local refinement. In the Stuart flow over $T\in[0.01,64]$, forward
prediction takes a few milliseconds, and hybrid refinement lowers the
long-time action values in a few seconds. The mean online hybrid runtime over
eight endpoint pairs is smaller than that of the baseline with
candidate screening and multistart optimization by a factor of
$8.2$--$11.4$.

The paths between neighboring vortex centers become longer as more
travel time is available, while their control cost decreases. At short
times, the analytical expansion explains this increase in length: an
order-$T$ deflection toward the favorable horizontal flow produces an
order-$T^2$ length correction. At longer times, the paths wind further
around the vortices, yet the fraction of cost spent along streamlines
first rises and then falls. Both component costs decrease, but their
relative rates of decrease change. This suggests a changing balance
between crossing streamlines and adjusting velocity to meet the
prescribed arrival time.

Further work on path selection and local refinement
could reduce the remaining action differences at long travel times.
Combining these improvements with a single operator trained across
travel times would make it easier to follow changes in the optimal
route as both the endpoints and arrival time vary. Energy-efficient
trajectories can exploit coherent structures in the background
flow~\cite{krishna2022finite}. Extending the present framework to other
flow geometries would help clarify how these structures shape the
optimal routes and the division of control effort along and across
streamlines.

\begin{acknowledgments}
This work was supported by the National Natural Science Foundation of
China (Grant No.\ 12201146) and the Natural Science Foundation of
Guangdong Province (Grant No.\ 2023A1515012197).
\end{acknowledgments}

\section*{AUTHOR DECLARATIONS}

\subsection*{Conflict of Interest}

The authors have no conflicts to disclose.

\subsection*{Author Contributions}

Qian Serena Hou: Methodology; Software;
Investigation; Writing -- original draft.

Zecheng Gan: Conceptualization; Methodology; Supervision; Writing -- review
and editing.

\section*{DATA AVAILABILITY}

The data that support the findings of this study are available
from the corresponding author upon reasonable request.

\appendix

\section{Operator Architecture Details}
\label{app:operator_architecture}

Both operators use an encoder--attention--decoder network to predict
the correction to the straight path. Related attention-based models
learn maps between function spaces~\cite{calvello2025continuum} and
reconstruct turbulent pressure time series from coarse
data~\cite{drikakis2024generalizability}. In the description below,
$B$ denotes the batch size, $N$ the number of paired tokens, $h$ the
encoder width, and $d=2$ the spatial dimension.

\subsection{Endpoint Encoders and Attention Blocks}

The initial and terminal encoders receive their respective endpoints
concatenated with the time embedding $\boldsymbol{\gamma}(s)$ from
Eq.~\eqref{eq:rff_time}. Each returns an array of $h$-dimensional
feature vectors:
\begin{equation}
    \mathbf{H}_0
    =
    \mathcal{E}_0\!\left([\boldsymbol{X}_0,\boldsymbol{\gamma}(s)]\right),
    \qquad
    \mathbf{H}_T
    =
    \mathcal{E}_T\!\left([\boldsymbol{X}_T,\boldsymbol{\gamma}(s)]\right).
    \label{eq:appendix_endpoint_encoders}
\end{equation}
The encoders $\mathcal{E}_0$ and $\mathcal{E}_T$ share the same design
but have independent parameters. Concatenating the corresponding
vectors $\boldsymbol{H}_{0,i}$ and $\boldsymbol{H}_{T,i}$ gives the
paired tokens
\begin{equation}
    \boldsymbol{Z}_i^0
    =
    [\boldsymbol{H}_{0,i},\boldsymbol{H}_{T,i}]
    \in\mathbb{R}^{2h},
    \qquad
    i=1,\ldots,N .
    \label{eq:appendix_paired_tokens}
\end{equation}

These tokens pass through $L$ blocks of multi-head self-attention and
pointwise feed-forward networks, with residual connections and layer
normalization~\cite{vaswani2017attention}. The resulting latent
representation
\[
    \mathbf{Z}^L\in\mathbb{R}^{B\times N\times 2h}
\]
is passed to the decoder along with the query-time embedding.
To supply the same time information to each token, we repeat the
embedding over the batch and token dimensions:
\begin{equation}
    \boldsymbol{\Gamma}(s)
    =
    \mathcal{P}_{N}\!\left(\boldsymbol{\gamma}(s)\right)
    \in
    \mathbb{R}^{B\times N\times d_t},
    \qquad
    d_t=1+2m .
    \label{eq:appendix_repeated_time}
\end{equation}
Here, $\mathcal{P}_{N}$ repeats the embedding for all $N$ tokens.
The $d_t=1+2m$ embedding entries contain the normalized time and a sine and cosine
for each of the $m$ Fourier frequencies.

\subsection{Decoder and Endpoint-Preserving Output}

We form the decoder input by concatenating the latent representation,
the initial position broadcast over the token dimension, and the
repeated time embedding:
\begin{equation}
    \mathbf{Y}
    =
    [\mathbf{Z}^L,\boldsymbol{X}_0,\boldsymbol{\Gamma}(s)]
    \in
    \mathbb{R}^{B\times N\times(2h+d+d_t)} .
    \label{eq:appendix_decoder_input}
\end{equation}
The pointwise decoder $\mathcal{D}$ then produces the array of
corrections
\begin{equation}
    \mathbf{C}_{\boldsymbol{\theta}_F}^{F}(\boldsymbol{X}_0,\boldsymbol{X}_T;s)
    =
    \mathcal{D}(\mathbf{Y})
    \in
    \mathbb{R}^{B\times N\times d}.
    \label{eq:appendix_decoder_output}
\end{equation}
Each output vector supplies the correction
$\boldsymbol{C}_{\boldsymbol{\theta}_F}^{F}$ in
Eq.~\eqref{eq:boundary_parameterization}, giving the predicted path
\begin{equation}
\begin{aligned}
    \boldsymbol{X}^{F}(s)&=\mathcal{G}_{\boldsymbol{\theta}_F}^{F}(\boldsymbol{X}_0,\boldsymbol{X}_T;s)\\
    &=(1-s)\boldsymbol{X}_0+s\boldsymbol{X}_T
    +4s(s-1)\boldsymbol{C}_{\boldsymbol{\theta}_F}^{F}(\boldsymbol{X}_0,\boldsymbol{X}_T;s).
\end{aligned}
    \label{eq:appendix_forward_output}
\end{equation}
Because the factor $4s(s-1)$ vanishes at both endpoints, the predicted
path satisfies
\[
    \boldsymbol{X}^{F}(0)=\boldsymbol{X}_0,
    \qquad
    \boldsymbol{X}^{F}(1)=\boldsymbol{X}_T.
\]
Sampling this path at $\{s_k\}_{k=0}^{N_t-1}$ gives the discrete
trajectory used to evaluate the action.

\subsection{Effect of Random Fourier Time Features}
\label{sec:rff_ablation}

Random Fourier features (RFFs) can help coordinate networks represent
high-frequency functions~\cite{tancik2020fourier}. To examine their
role in the predicted trajectories, we compare two versions of the
hybrid solver that differ only in the encoding of $s=t/T$. The encoder,
attention, and decoder designs, as well as the training and refinement
procedures, are otherwise unchanged. The RFF model uses
\begin{equation}
\boldsymbol{\gamma}_{\mathrm{RFF}}(s)
=
\left[
s,\,
\{\cos(\omega_j s)\}_{j=1}^{m},\,
\{\sin(\omega_j s)\}_{j=1}^{m}
\right],
\end{equation}
and the no-RFF model uses
\begin{equation}
\boldsymbol{\gamma}_{\mathrm{no\text{-}RFF}}(s)=[s].
\end{equation}

\begin{figure*}[t]
    \centering
    \includegraphics[width=0.96\textwidth]{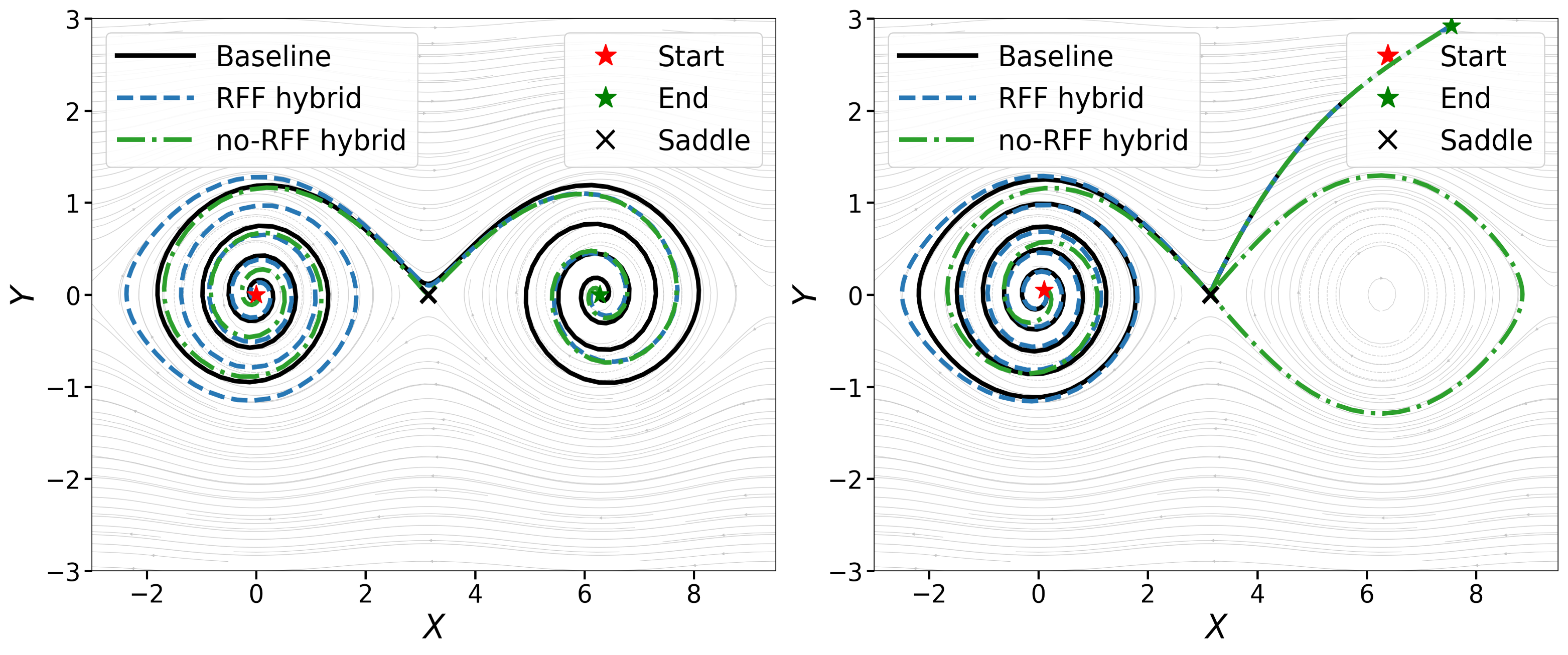}
    \caption{
    Effect of random Fourier time features on the hybrid trajectories at
    $T=64$ for center-to-center paths (left) and a non-symmetric endpoint
    pair (right). Black: numerical reference; blue: hybrid solution with
    RFFs; green: hybrid solution without RFFs. The corresponding action
    values are given in the text.
    }
    \label{fig:rff_no_rff_comparison}
\end{figure*}

Figure~\ref{fig:rff_no_rff_comparison} shows the resulting hybrid paths
and the numerical reference at $T=64$. For the center-to-center pair
in the left panel, the actions are
\begin{equation*}
\begin{aligned}
L_{\mathrm{Numerical}} &= 0.204325,\\
L_{\mathrm{RFF}} &= 0.264686,\\
L_{\mathrm{no\text{-}RFF}} &= 0.302164.
\end{aligned}
\end{equation*}
For the non-symmetric endpoint pair in the right panel, they are
\begin{equation*}
\begin{aligned}
L_{\mathrm{Numerical}} &= 0.828754,\\
L_{\mathrm{RFF}} &= 0.832514,\\
L_{\mathrm{no\text{-}RFF}} &= 0.924033.
\end{aligned}
\end{equation*}
The hybrid action is lower with RFFs in both cases. The center-to-center
trajectories appear similar despite their different actions, while the
non-symmetric pair shows a clearer change in geometry: without RFFs,
the path makes an additional turn around the vortex near the terminal
position; with RFFs, it follows the reference more closely.

\section{Reverse Training and Action Identities}
\label{app:reverse_training}

For reverse training, we exchange the endpoints and reverse the drift.
The network starts from the selected forward checkpoint,
\begin{equation}
    \boldsymbol{\theta}_R^{(0)}=\boldsymbol{\theta}_F^{\mathrm{best}},
    \label{eq:appendix_reverse_initialization}
\end{equation}
and its output on the normalized time grid is
\begin{equation}
    \boldsymbol{X}_j^{R,\mathrm{raw}}=\mathcal{G}_{\boldsymbol{\theta}_R}^R(\boldsymbol{X}_T,\boldsymbol{X}_0;s_j),
    \qquad s_j=\frac{j}{N_t-1},
    \label{eq:appendix_reverse_samples}
\end{equation}
with points ordered from $\boldsymbol{X}_T$ to $\boldsymbol{X}_0$.
Training minimizes the average action with drift $-\boldsymbol{b}$,
\begin{equation}
    \min_{\boldsymbol{\theta}_R}\;\mathbb E_{(\boldsymbol{X}_0,\boldsymbol{X}_T)}
    [\widehat L_T(\mathcal{X}^{R,\mathrm{raw}}_{\boldsymbol{\theta}_R};-\boldsymbol{b})].
    \label{eq:appendix_reverse_action}
\end{equation}
For each endpoint pair, this action is
\begin{equation}
\begin{aligned}
    &\widehat L_T(\mathcal{X}^{R,\mathrm{raw}};-\boldsymbol{b})\\
    &\quad=\Delta t\sum_{j=0}^{N_t-2}
    \left\|
    \frac{\boldsymbol{X}_{j+1}^{R,\mathrm{raw}}-\boldsymbol{X}_j^{R,\mathrm{raw}}}{\Delta t}
    +\boldsymbol{b}\!\left(\frac{\boldsymbol{X}_{j+1}^{R,\mathrm{raw}}+\boldsymbol{X}_j^{R,\mathrm{raw}}}{2}\right)
    \right\|_2^2.
\end{aligned}
    \label{eq:expanded_reverse_action}
\end{equation}
After selecting the checkpoint with the lowest reverse validation
action, we reverse its prediction in time to obtain a path in the
original endpoint order:
\begin{equation}
    \boldsymbol{X}^R(s)=\mathcal{G}_{\boldsymbol{\theta}_R}^R(\boldsymbol{X}_T,\boldsymbol{X}_0;1-s).
    \label{eq:appendix_reoriented_reverse}
\end{equation}

Reversing both the path and the drift preserves the action. For a
continuous path $\boldsymbol{X}$, the time-reversal operator is
\begin{equation}
    (\mathcal R \boldsymbol{X})(t)=\boldsymbol{X}(T-t).
    \label{eq:appendix_time_reversal}
\end{equation}
The reversed velocity is $-\dot{\boldsymbol{X}}(T-t)$, so substituting
$\tau=T-t$ in the action gives
\begin{equation}
\begin{aligned}
    L_T[\mathcal R \boldsymbol{X};-\boldsymbol{b}]
    &=\int_0^T|{-\dot{\boldsymbol{X}}(T-t)}+\boldsymbol{b}(\boldsymbol{X}(T-t))|^2\,\mathrm dt\\
    &=L_T[\boldsymbol{X};\boldsymbol{b}].
\end{aligned}
    \label{eq:appendix_reverse_identity}
\end{equation}
\subsection{Discrete identity}
\label{app:discrete_reverse}

On the uniform grid, let
$(\mathcal R_h\mathcal{X})_j=\boldsymbol{X}_{N_t-1-j}$. Reversing a
segment changes the sign of its velocity and preserves its midpoint.
Reversing the drift therefore changes only the sign of the control
residual, and the discrete action obeys the same identity exactly:
\begin{equation}
    \widehat L_T(\mathcal R_h\mathcal{X};-\boldsymbol{b})
    =\widehat L_T(\mathcal{X};\boldsymbol{b}).
    \label{eq:discrete_reverse_identity}
\end{equation}
Thus, the forward and reverse problems have the same action after
time reversal, although sequential training can produce different
approximations. The hybrid solver uses segments from both predictions.

\section{Hybrid Stitching and Fixed-Endpoint Relaxation}
\label{app:hybrid_details}

We stitch an initial segment of $\boldsymbol{X}^F$ to a terminal segment
of $\boldsymbol{X}^R$, with both paths ordered from $\boldsymbol{X}_0$
to $\boldsymbol{X}_T$. We choose interior cut points closest to the line
$x=\pi$ through the saddle $(\pi,0)$ between neighboring vortices.
Their indices on the two paths form the sets $\mathcal I_F$ and
$\mathcal I_R$, respectively, both subsets of $\{1,\ldots,N_t-2\}$.

We accept a pair $(i,j)\in\mathcal I_F\times\mathcal I_R$ when the
vertical separation of its cut points satisfies
\begin{equation}
    \left|
    X_{i,y}^{F}-X_{j,y}^{R}
    \right|
    \leq \tau_y,
    \qquad
    \tau_y=1 .
    \label{eq:appendix_join_condition}
\end{equation}

The two segments are joined at their mean height on $x=\pi$,
\begin{equation}
    \boldsymbol{q}_{ij}
    =
    \left(
    \pi,
    \frac{X_{i,y}^{F}+X_{j,y}^{R}}{2}
    \right).
    \label{eq:appendix_join_point}
\end{equation}

Replacing both cut points by $\boldsymbol{q}_{ij}$ gives the candidate
\begin{equation}
    \mathcal{Z}_{ij}^{\mathrm{raw}}
    =
    \left[
    \boldsymbol{X}_0^{F},\ldots,\boldsymbol{X}_{i-1}^{F},
    \boldsymbol{q}_{ij},
    \boldsymbol{X}_{j+1}^{R},\ldots,\boldsymbol{X}_{N_t-1}^{R}
    \right].
    \label{eq:appendix_raw_stitch}
\end{equation}

We linearly resample the left and right segments to $n_L$ and $n_R$
points, respectively. The joining point is the last point of the left
segment and the first point of the right segment, but is retained only
once in the combined path. On the prescribed time grid, this gives
\begin{equation}
    n_L+n_R-1=N_t,\qquad
    t_{\mathrm{join}}=(n_L-1)\Delta t.
    \label{eq:stitch_time_allocation}
\end{equation}
Let $N_c$ be the number of stitched candidates constructed from the
accepted cut-point pairs, and denote their resampled paths by
$\{\mathcal{Z}^{(r)}\}_{r=1}^{N_c}$. We evaluate each candidate using the
midpoint action in Eq.~\eqref{eq:discrete_action} on this grid and select
the one with the lowest action:
\begin{equation}
    r^*
    =
    \underset{1\leq r\leq N_c}{\arg\min}\;
    \widehat{L}_{T}\!\left(\mathcal{Z}^{(r)};\boldsymbol{b}\right),
    \qquad
    \mathcal{Z}^{(0)}=\mathcal{Z}^{(r^*)}.
    \label{eq:appendix_candidate_selection}
\end{equation}

Starting from $\mathcal{Z}^{(0)}$, we optimize all interior positions,
including the join, while fixing the endpoints:
\begin{equation}
\begin{aligned}
    \min_{\boldsymbol{Z}_1,\ldots,\boldsymbol{Z}_{N_t-2}}\quad &\widehat L_T(\mathcal{Z};\boldsymbol{b}),\\
    \text{subject to}\quad & \boldsymbol{Z}_0=\boldsymbol{X}_0,\quad \boldsymbol{Z}_{N_t-1}=\boldsymbol{X}_T.
\end{aligned}
\label{eq:appendix_hybrid_relaxation}
\end{equation}
We first use Adam, then initialize L-BFGS from the lowest-action Adam
iterate $\mathcal{Z}^{\mathrm{Adam}}$. L-BFGS uses a strong-Wolfe line
search~\cite{kingma2015adam,liu1989limited} and returns
$\mathcal{Z}^{\mathrm{L\text{-}BFGS}}$. Comparing the two actions gives
the final hybrid path:
\begin{equation}
    \mathcal{X}^{H}
    =
    \underset{
    \mathcal{Z}\in
    \left\{
    \mathcal{Z}^{\mathrm{Adam}},
    \mathcal{Z}^{\mathrm{L\text{-}BFGS}}
    \right\}
    }{\arg\min}\;
    \widehat{L}_{T}(\mathcal{Z};\boldsymbol{b}),
    \qquad
    L^{H}=\widehat L_T(\mathcal{X}^{H};\boldsymbol{b}).
    \label{eq:appendix_hybrid_path}
\end{equation}

Path-segment recombination followed by local optimization has also been
used in population-based searches for molecular transition
paths~\cite{lee2017multiple}.

\section{Stream Function and Controlled Motion}
\label{app:action_details}

In a steady two-dimensional incompressible flow, the velocity can be
written in terms of a stream function $\psi$ as
\begin{equation}
    \boldsymbol{b}(\boldsymbol{X})=\mathbf{J}\nabla\psi(\boldsymbol{X}),
    \qquad \mathbf{J}=\begin{pmatrix}0&1\\-1&0\end{pmatrix}.
    \label{eq:appendix_fluid_drift}
\end{equation}
The matrix $\mathbf{J}$ rotates $\nabla\psi$ clockwise by $\pi/2$,
so $\boldsymbol{b}$ is tangent to the level sets of $\psi$. For twice
continuously differentiable $\psi$, the mixed derivatives cancel,
giving $\nabla\cdot\boldsymbol{b}=\partial_x\partial_y\psi-\partial_y\partial_x\psi=0$.
The antisymmetry of $\mathbf{J}$ then implies that the stream function
is conserved along an uncontrolled trajectory:
\begin{equation}
    \frac{\mathrm d}{\mathrm dt}\psi(\boldsymbol{X}(t))
    =\nabla\psi(\boldsymbol{X}(t))^{\mathsf T}\mathbf{J}\nabla\psi(\boldsymbol{X}(t))=0.
    \label{eq:appendix_stream_conservation}
\end{equation}
The tracer therefore remains on its initial streamline.

With control, the rate of change of the stream function is
$\nabla\psi\cdot\boldsymbol{r}$. Wherever $|\boldsymbol{b}|>0$,
$\nabla\psi$ is orthogonal to $\boldsymbol{r}_{\parallel}$, so
Eq.~\eqref{eq:controlled_dynamics} gives
\begin{equation}
\begin{aligned}
    \frac{\mathrm d}{\mathrm dt}\psi(\boldsymbol{X}(t))
    &=\nabla\psi(\boldsymbol{X}(t))\cdot
    [\boldsymbol{b}(\boldsymbol{X}(t))+\boldsymbol{r}(t)]\\
    &=\nabla\psi(\boldsymbol{X}(t))\cdot\boldsymbol{r}_{\perp}(t).
\end{aligned}
    \label{eq:appendix_controlled_streamfunction}
\end{equation}
Only the normal component changes the stream-function value; the
along-flow component changes the tracer's velocity along a streamline.
For the Stuart flow, closed streamlines surround the centers
$(2k\pi,0)$, and separatrices through the saddles at $((2k+1)\pi,0)$
bound the recirculating regions, for integer $k$. The vortex row extends
along $x$, with $y$ transverse to it. Moving from one recirculating
region to the next therefore requires control across streamlines.

\section{Numerical Baseline Construction}
\label{sec:numerical_baseline}

The numerical baseline starts from paths with different windings around
the two Stuart vortices. We screen these paths by their initial action
and optimize the selected candidates independently. For endpoints
$\boldsymbol{X}_0,\boldsymbol{X}_T$, each candidate is sampled on the
time grid
\[
\begin{gathered}
\boldsymbol{X}_0,\boldsymbol{X}_T\in\mathbb{R}^{2},\qquad \Delta t=\frac{T}{N_t-1},\\
t_j=j\Delta t,\qquad j=0,\ldots,N_t-1.
\end{gathered}
\]
We write the discrete trajectory as
\[
\mathcal{Z}=(\boldsymbol{Z}_0,\ldots,\boldsymbol{Z}_{N_t-1}),\qquad
\boldsymbol{Z}_j\in\mathbb{R}^{2},
\]
with endpoint constraints
\[
\boldsymbol{Z}_0=\boldsymbol{X}_0,\qquad \boldsymbol{Z}_{N_t-1}=\boldsymbol{X}_T .
\]
We evaluate the candidates with the midpoint action from
Eq.~\eqref{eq:discrete_action}, denoted by
$\widehat{\mathcal L}_T=\widehat L_T$ here:
\begin{equation}
\widehat{\mathcal L}_T(\mathcal{Z};\boldsymbol{b})
=
\Delta t
\sum_{j=0}^{N_t-2}
\left\|
\frac{\boldsymbol{Z}_{j+1}-\boldsymbol{Z}_j}{\Delta t}
-
\boldsymbol{b}\!\left(
\frac{\boldsymbol{Z}_{j+1}+\boldsymbol{Z}_j}{2}
\right)
\right\|_2^2 .
\label{eq:numerical_discrete_action}
\end{equation}
Local optimization minimizes this action over the interior points
while holding the endpoints fixed:
\begin{equation}
\begin{aligned}
\min_{\boldsymbol{Z}_1,\ldots,\boldsymbol{Z}_{N_t-2}}\quad
&\widehat{\mathcal L}_T(\mathcal{Z};\boldsymbol{b}),\\
\text{subject to}\quad
&\boldsymbol{Z}_0=\boldsymbol{X}_0,\quad \boldsymbol{Z}_{N_t-1}=\boldsymbol{X}_T .
\end{aligned}
\label{eq:numerical_optimization}
\end{equation}

For each selected candidate, we solve this problem using Adam followed
by L-BFGS with a strong-Wolfe line search. We denote the corresponding
solver maps by $\mathcal{S}_{\mathrm{Adam}}$ and
$\mathcal{S}_{\mathrm{L\text{-}BFGS}}$, respectively. The candidate with
the lowest final action provides the numerical reference.

\subsection{Numerical Initialization from Geometrically Distinct Candidates}
\label{sec:multiple_topological_candidates}

Each winding path consists of two spiral branches joined between the
vortices. For endpoints at neighboring vortex centers, let
\[
\boldsymbol{c}_L=(0,0),\qquad \boldsymbol{c}_R=(2\pi,0)
\]
with $\boldsymbol{X}_0=\boldsymbol{c}_L$ and
$\boldsymbol{X}_T=\boldsymbol{c}_R$. The left branch leaves
$\boldsymbol{c}_L$ and the right branch approaches $\boldsymbol{c}_R$.
Their joining point and windings are specified by
\[
(r,k_L,k_R,\sigma)
\in
\mathcal{R}_{\mathrm{bridge}}\times\mathcal K_L\times\mathcal K_R
\times\{-1,+1\},
\]
where \(r\in\mathcal{R}_{\mathrm{bridge}}\) sets the bridge height,
\(\sigma\in\{-1,+1\}\) selects its side of the axis, and the winding
numbers \(k_L\in\mathcal K_L\), \(k_R\in\mathcal K_R\) specify the
turns around the two vortices. The branches meet at \(x=\pi\):
\begin{equation}
\boldsymbol{q}_{r,\sigma}
=
\left(\pi,\sigma r\right),
\qquad r\in\mathcal{R}_{\mathrm{bridge}} .
\label{eq:numerical_stitch_point}
\end{equation}

To construct the left branch, we first express the joining point in
polar coordinates relative to $\boldsymbol{c}_L$:
\[
R_L=\|\boldsymbol{q}_{r,\sigma}-\boldsymbol{c}_L\|_2,
\qquad
\phi_L=\arg(\boldsymbol{q}_{r,\sigma}-\boldsymbol{c}_L).
\]
Parameterizing the left branch by \(u\in[0,1]\), we set
\begin{equation}
\boldsymbol{P}_L^{(r,k_L,\sigma)}(u)
=
\boldsymbol{c}_L+
uR_L
\begin{bmatrix}
\cos\!\left(\phi_L+2\pi k_L(1-u)\right)\\[2mm]
\sin\!\left(\phi_L+2\pi k_L(1-u)\right)
\end{bmatrix}.
\label{eq:left_topological_branch}
\end{equation}
Its radius increases from zero to $R_L$, giving the endpoint values
\[
\boldsymbol{P}_L^{(r,k_L,\sigma)}(0)=\boldsymbol{c}_L=\boldsymbol{X}_0,
\qquad
\boldsymbol{P}_L^{(r,k_L,\sigma)}(1)=\boldsymbol{q}_{r,\sigma}.
\]
The integer \(k_L\) sets the number and orientation of windings.
For the right branch, the polar coordinates relative to
$\boldsymbol{c}_R$ are
\[
R_R=\|\boldsymbol{q}_{r,\sigma}-\boldsymbol{c}_R\|_2,
\qquad
\phi_R=\arg(\boldsymbol{q}_{r,\sigma}-\boldsymbol{c}_R).
\]
The right branch runs from the joining point to the right center,
with decreasing radius and parameter \(v\in[0,1]\):
\begin{equation}
\boldsymbol{P}_R^{(r,k_R,\sigma)}(v)
=
\boldsymbol{c}_R+
(1-v)R_R
\begin{bmatrix}
\cos\!\left(\phi_R+2\pi k_Rv\right)\\[2mm]
\sin\!\left(\phi_R+2\pi k_Rv\right)
\end{bmatrix}.
\label{eq:right_topological_branch}
\end{equation}
It satisfies
\[
\boldsymbol{P}_R^{(r,k_R,\sigma)}(0)=\boldsymbol{q}_{r,\sigma},
\qquad
\boldsymbol{P}_R^{(r,k_R,\sigma)}(1)=\boldsymbol{c}_R=\boldsymbol{X}_T.
\]

Concatenating the two branches gives the raw candidate
\begin{equation}
\boldsymbol{Z}_{\mathrm{raw}}^{(r,k_L,k_R,\sigma)}
=
\boldsymbol{P}_L^{(r,k_L,\sigma)}
\;\Vert\;
\boldsymbol{P}_R^{(r,k_R,\sigma)},
\label{eq:raw_stitched_candidate}
\end{equation}
where \(\Vert\) denotes concatenation with the common point
\(\boldsymbol{q}_{r,\sigma}\) included only once.
We linearly resample each raw path along its cumulative arc length
to obtain \(N_t\) points. Assigning these points in order to the uniform
time grid gives the discrete candidate
\[
\mathcal{Z}^{(r,k_L,k_R,\sigma)}
=
\left(
\boldsymbol{Z}_0^{(r,k_L,k_R,\sigma)},\ldots,
\boldsymbol{Z}_{N_t-1}^{(r,k_L,k_R,\sigma)}
\right).
\]
Collecting these paths gives the candidate set
\begin{equation}
\mathcal C_{\mathrm{topo}}
=\left\{ \mathcal{Z}^{(r,k_L,k_R,\sigma)}:
\begin{array}{l}
r\in\mathcal{R}_{\mathrm{bridge}},\ k_L\in\mathcal K_L,\\
k_R\in\mathcal K_R,\ \sigma\in\{-1,+1\}
\end{array}\right\}.
\label{eq:topological_candidate_set}
\end{equation}

We also include the straight path between the endpoints,
\begin{equation}
\boldsymbol{Z}_j^{\mathrm{straight}}
=
(1-s_j)\boldsymbol{X}_0+s_j\boldsymbol{X}_T,
\qquad
s_j=\frac{j}{N_t-1}.
\label{eq:straight_candidate}
\end{equation}
The complete initialization pool is then
\begin{equation}
\mathcal C_{\mathrm{num}}
=
\left\{
\mathcal{Z}^{\mathrm{straight}}
\right\}
\cup
\mathcal C_{\mathrm{topo}} .
\label{eq:numerical_candidate_set}
\end{equation}
With parameter sets of sizes
\[
|\mathcal{R}_{\mathrm{bridge}}|=9,\qquad
|\mathcal K_L|=6,\qquad
|\mathcal K_R|=2,
\]
and both bridge orientations, the total number of candidates is
\begin{equation}
N_{\mathrm{num}}
=
1+
|\mathcal{R}_{\mathrm{bridge}}|
|\mathcal K_L|
|\mathcal K_R|
\cdot 2
=
1+9\times6\times2\times2
=
217 .
\label{eq:numerical_candidate_count}
\end{equation}

We index the pool as
\(\mathcal C_{\mathrm{num}}=\{\mathcal{Z}^{(q)}\}_{q=1}^{N_{\mathrm{num}}}\)
and compute \(\widehat{\mathcal L}_T(\mathcal{Z}^{(q)};\boldsymbol{b})\)
for all 217 candidates. The index set
\(\mathcal I_8\subset\{1,\ldots,N_{\mathrm{num}}\}\) selects the
eight paths with the lowest initial actions. We optimize these paths
independently, first with Adam,
\begin{equation}
\mathcal{Z}^{(q),\mathrm{Adam}}
=
\mathcal{S}_{\mathrm{Adam}}
\left(
\mathcal{Z}^{(q)};\boldsymbol{b},T
\right),
\qquad
q\in\mathcal I_8,
\label{eq:adam_each_candidate}
\end{equation}
then with L-BFGS initialized from the Adam output,
\begin{equation}
\mathcal{Z}^{(q),\mathrm{LBFGS}}
=
\mathcal{S}_{\mathrm{L\text{-}BFGS}}
\left(
\mathcal{Z}^{(q),\mathrm{Adam}};\boldsymbol{b},T
\right),
\qquad q\in\mathcal I_8.
\label{eq:lbfgs_each_candidate}
\end{equation}
The numerical baseline is the path with the lowest final action
among these eight optimized candidates:
\begin{equation}
\begin{aligned}
q^\star
&=
\underset{q\in\mathcal I_8}{\operatorname{arg\,min}}
\;\widehat{\mathcal L}_T
\left(\mathcal{Z}^{(q),\mathrm{LBFGS}};\boldsymbol{b}\right),\\
\mathcal{Z}_{\mathrm{num}}^\star
&=\mathcal{Z}^{(q^\star),\mathrm{LBFGS}},
\end{aligned}
\label{eq:best_numerical_candidate}
\end{equation}
with reported action
\begin{equation}
L_{\mathrm{num}}
=
\widehat{\mathcal L}_T
\left(
\mathcal{Z}_{\mathrm{num}}^\star;\boldsymbol{b}
\right).
\label{eq:numerical_final_action}
\end{equation}

\subsection{Numerical Initialization with a Single Straight-Line Candidate}
\label{sec:straight_line_numerical}

To examine the effect of initialization, we repeat local optimization
using only the straight-line guess in Eq.~\eqref{eq:straight_candidate}.
The endpoints and Adam--L-BFGS procedure remain the same, giving
\begin{equation}
\mathcal{Z}_{\mathrm{straight}}^\star
=
\mathcal{S}_{\mathrm{L\text{-}BFGS}}
\left[
\mathcal{S}_{\mathrm{Adam}}
\left(
\mathcal{Z}^{\mathrm{straight}};\boldsymbol{b},T
\right);\boldsymbol{b},T
\right].
\label{eq:straight_line_relaxation}
\end{equation}
The resulting action is
\begin{equation}
L_{\mathrm{straight}}
=
\widehat{\mathcal{L}}_T
\left(
\mathcal{Z}_{\mathrm{straight}}^\star;\boldsymbol{b}
\right).
\label{eq:straight_line_action}
\end{equation}

\begin{figure*}[t]
    \centering
    \includegraphics[width=0.96\textwidth]{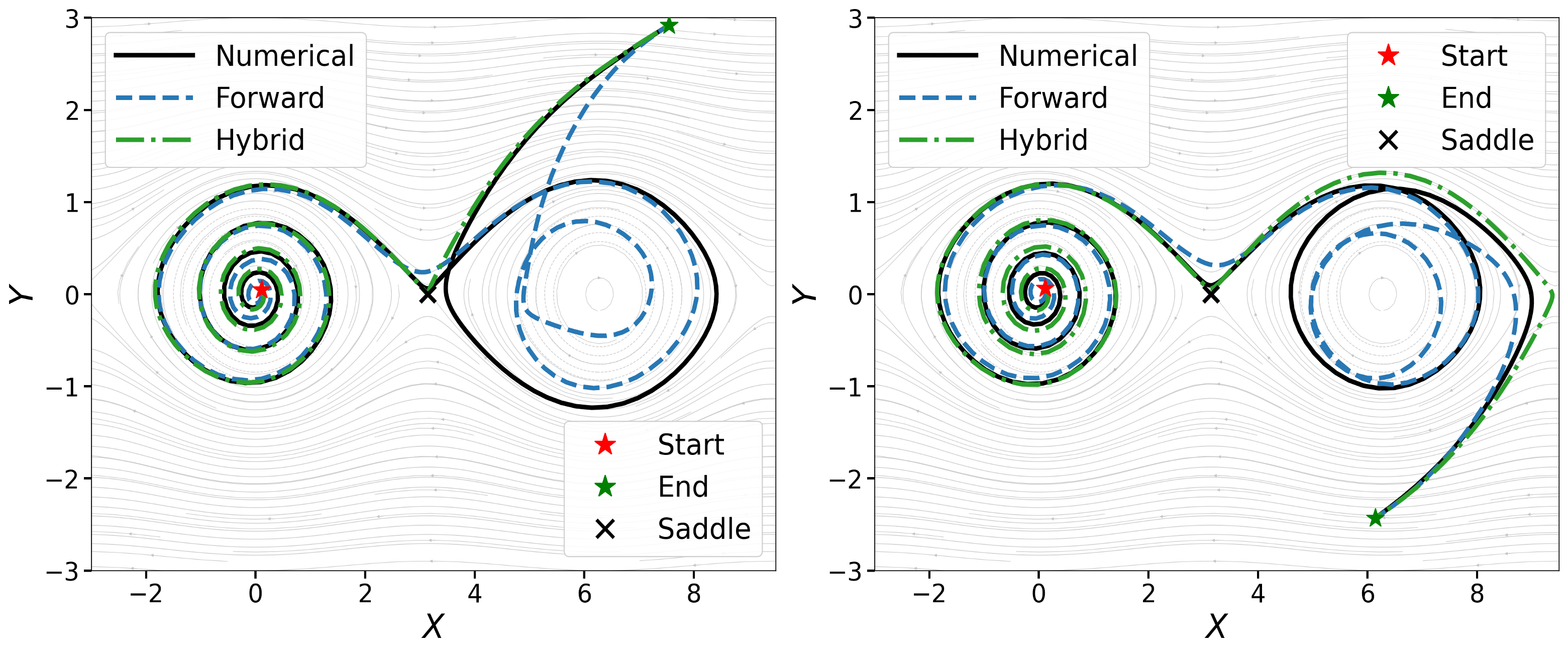}
    \caption{Effect of the initial path on local optimization. The
    numerical solution initialized from a straight line is shown in
    black solid, the forward prediction in blue dashed, and the hybrid
    path in green dash-dotted. Refinement from the stitched learned path
    gives a lower final action in both examples.}
    \label{fig:single_comparison}
\end{figure*}

Figure~\ref{fig:single_comparison} compares the single-start numerical
solution with the forward and hybrid paths. The single-start, forward,
and hybrid actions are $0.893730$, $3.405290$, and $0.848162$ in the left
example, and $0.206215$, $0.645332$, and $0.114500$ in the right example.
In both cases, local optimization reaches a lower action from the
stitched predicted path than from the straight-line guess.

\section{Additional Long-Time Trajectories}
\label{app:long_time_examples}

\begin{figure*}[t]
    \centering
    \includegraphics[width=0.96\textwidth]{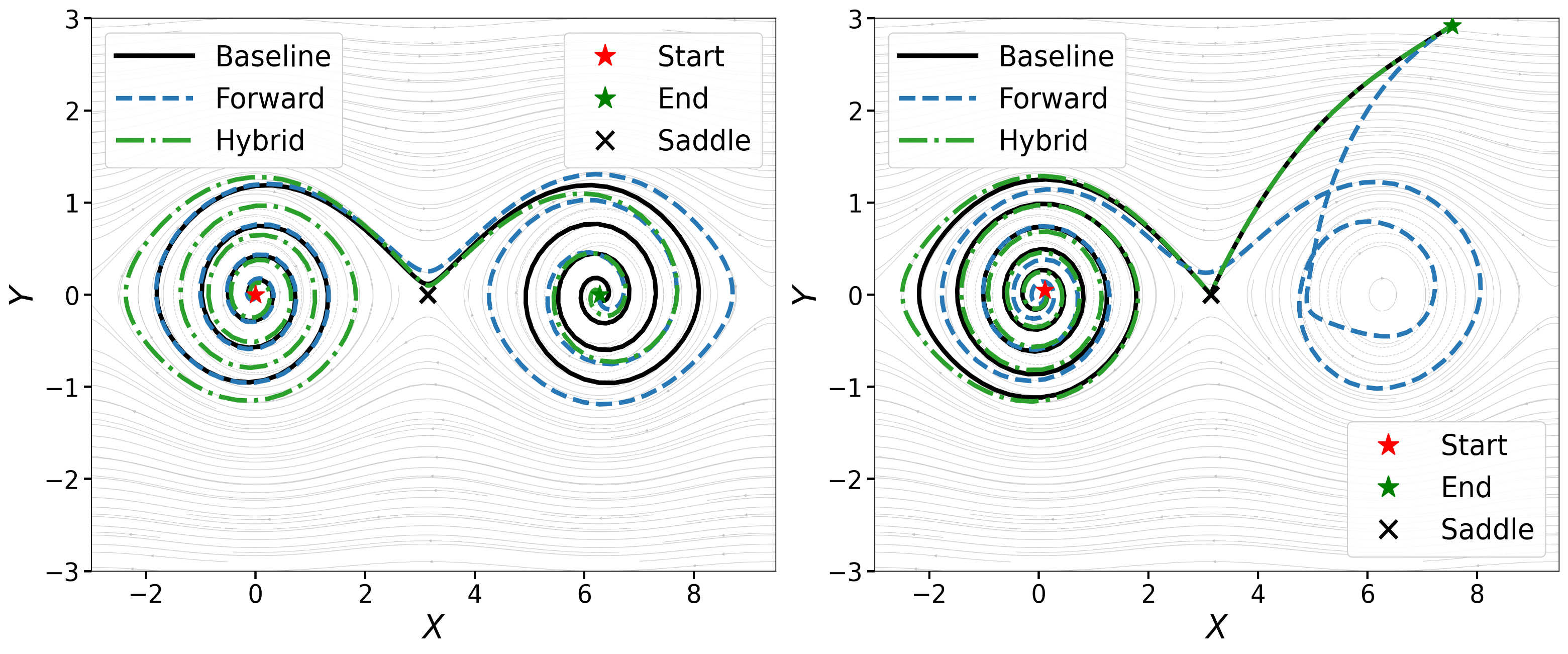}
    \caption{Center-to-center and non-symmetric trajectories at $T=64$.
    The numerical reference, forward prediction, and hybrid path are
    shown by black solid, blue dashed, and green dash-dotted lines,
    respectively. The corresponding action values are given in the text.}
    \label{fig:T64}
\end{figure*}

Figure~\ref{fig:T64} shows two examples at $T=64$. For the
center-to-center pair, all three paths have similar winding patterns,
with actions of $0.204325$, $0.289155$, and $0.264686$ for the
numerical reference, forward prediction, and hybrid path, respectively.
The hybrid action is lower than the forward value but remains above
the reference. For the non-symmetric pair, the corresponding actions
are $0.828754$, $3.40529$, and $0.832514$. Here, the hybrid solver
changes the route substantially, bringing both the path geometry and
the action closer to the reference.

\section{Short-Time Expansion of the Path Length}
\label{app:short_time_length}

We obtain the short-time increase in path length by expanding the
minimum-action path about the straight chord between neighboring
vortex centers. For fixed $0<\eta<1$, set $c=2\pi$ and write the
minimizing path in normalized time as
$\boldsymbol{Q}_T(s)=\boldsymbol{X}^{\star}(Ts)$, where $s=t/T$,
$\boldsymbol{Q}_T(0)=(0,0)$, and $\boldsymbol{Q}_T(1)=(c,0)$.
Multiplying the action by $T$ removes its leading $1/T$ scale while
preserving the minimizing path:
\begin{equation}
\begin{aligned}
    \mathcal F_T[\boldsymbol{Q}]&=\int_0^1|\boldsymbol{Q}'-T\boldsymbol{b}(\boldsymbol{Q})|^2\,\mathrm ds,\\
    \mathcal F_T[\boldsymbol{Q}_T]&=T L_T[\boldsymbol{X}^{\star};\boldsymbol{b}].
\end{aligned}
    \label{eq:short_length_functional}
\end{equation}
Primes denote derivatives with respect to $s$, and the expansions below
hold as $T\to0$ at fixed $\eta$.

At $T=0$, the chord $\boldsymbol{q}(s)=(cs,0)$ is the unique
minimizer. The short-time path is a small perturbation of this straight
line and satisfies the Euler--Lagrange equation
\begin{equation}
    \boldsymbol{Q}_T''=T\bigl(D\boldsymbol{b}(\boldsymbol{Q}_T)-D\boldsymbol{b}(\boldsymbol{Q}_T)^{\mathsf T}\bigr)\boldsymbol{Q}_T'
    +T^2D\boldsymbol{b}(\boldsymbol{Q}_T)^{\mathsf T}\boldsymbol{b}(\boldsymbol{Q}_T),
    \label{eq:short_length_el}
\end{equation}
where $D\boldsymbol{b}$ is the drift Jacobian. Since the drift and its
derivatives remain bounded at fixed $\eta<1$, comparison with the
chord and Eq.~\eqref{eq:short_length_el} keep the minimizing path and
its slope close to those of the chord as $T\to0$. The linearized
equation for a path perturbation $\boldsymbol{v}$ is
$\boldsymbol{v}''=0$ with zero endpoint values. Its only solution is
$\boldsymbol{v}=0$, so the chord continues uniquely to a smooth
short-time path. We expand the path and its slope in powers of $T$,
uniformly in $s$.

At order $T$, Eq.~\eqref{eq:short_length_el} gives a
purely vertical correction with component $\chi$,
\begin{equation}
    \boldsymbol{Q}_T(s)=(cs,0)+T(0,\chi(s))+O(T^2),
    \label{eq:short_length_path_first}
\end{equation}
where $\chi$ satisfies
\begin{equation}
    \chi''(s)=-\frac{c(1-\eta^2)}{(1-\eta\cos cs)^2},
    \qquad \chi(0)=\chi(1)=0.
    \label{eq:short_length_chi}
\end{equation}
Here the forcing is $-c\Delta\psi$ evaluated on the chord, while the
horizontal forcing vanishes. Since $\chi''<0$ and $\chi$ vanishes at
both endpoints, the path bends into $y>0$, where the positive
horizontal flow assists motion toward the destination.

The reflection $\mathbf{P}=\operatorname{diag}(1,-1)$ leaves both
endpoints fixed and satisfies
$\boldsymbol{b}(\mathbf{P}\boldsymbol{Q})=-\mathbf{P}\boldsymbol{b}(\boldsymbol{Q})$,
so changing the sign of $T$ in the regular expansion reflects the
path across the $x$ axis:
\begin{equation}
    \mathcal F_{-T}[\mathbf{P}\boldsymbol{Q}]=\mathcal F_T[\boldsymbol{Q}],
    \qquad \boldsymbol{Q}_{-T}=\mathbf{P} \boldsymbol{Q}_T.
    \label{eq:short_length_parity}
\end{equation}
The horizontal component is therefore even in $T$ and the vertical
component odd. With $\zeta$ denoting the leading horizontal correction,
\begin{equation}
\begin{aligned}
    Q_{T,x}(s)&=cs+T^2\zeta(s)+O(T^4),\\
    Q_{T,y}(s)&=T\chi(s)+O(T^3),
\end{aligned}
    \label{eq:short_length_path_parity}
\end{equation}
where the fixed endpoints give $\zeta(0)=\zeta(1)=0$. The speed becomes
\begin{equation}
    |\boldsymbol{Q}_T'|=c+T^2\left(\zeta'+\frac{|\chi'|^2}{2c}\right)+O(T^4).
    \label{eq:short_length_speed}
\end{equation}
The contribution of $\zeta'$ integrates to zero because the endpoints
are fixed. The leading increase in length therefore depends only on
the transverse slope:
\begin{equation}
\begin{aligned}
    \ell(T)&=\int_0^1|\boldsymbol{Q}_T'|\,\mathrm ds
    =c+a_{\ell}(\eta)T^2+O(T^4),\\
    a_{\ell}(\eta)&=\frac{1}{2c}\int_0^1|\chi'(s)|^2\,\mathrm ds>0.
\end{aligned}
    \label{eq:short_length_coefficient}
\end{equation}
Integrating Eq.~\eqref{eq:short_length_chi} gives
\begin{equation}
    \chi'(s)=\frac{c}{2\sqrt{1-\eta^2}}
    -c(1-\eta^2)\int_0^s
    \frac{\mathrm dr}{(1-\eta\cos cr)^2}.
    \label{eq:short_length_chi_prime}
\end{equation}
The endpoint conditions fix the integration constant. At $\eta=0.5$,
\begin{equation}
\begin{aligned}
    \int_0^1|\chi'|^2\,\mathrm ds&\simeq2.101420022,\\
    a_{\ell}(0.5)&\simeq0.167225692.
\end{aligned}
    \label{eq:short_length_coefficient_value}
\end{equation}

For the action, the term linear in $T$ in
$\mathcal F_T[\boldsymbol{Q}_T]$ vanishes: the drift satisfies
$\boldsymbol{b}(\boldsymbol{q})\cdot\boldsymbol{q}'=0$ along the
chord, and the first-order kinetic correction integrates to zero at
fixed endpoints. Hence
$L_T[\boldsymbol{X}^{\star};\boldsymbol{b}]=c^2/T+O(T)$.

\section{Reference Cost Decomposition}
\label{app:implementation}
\label{app:baseline_decomposition}

\begin{figure*}[tp]
    \centering
    \includegraphics[width=0.74\textwidth,height=0.79\textheight,keepaspectratio]{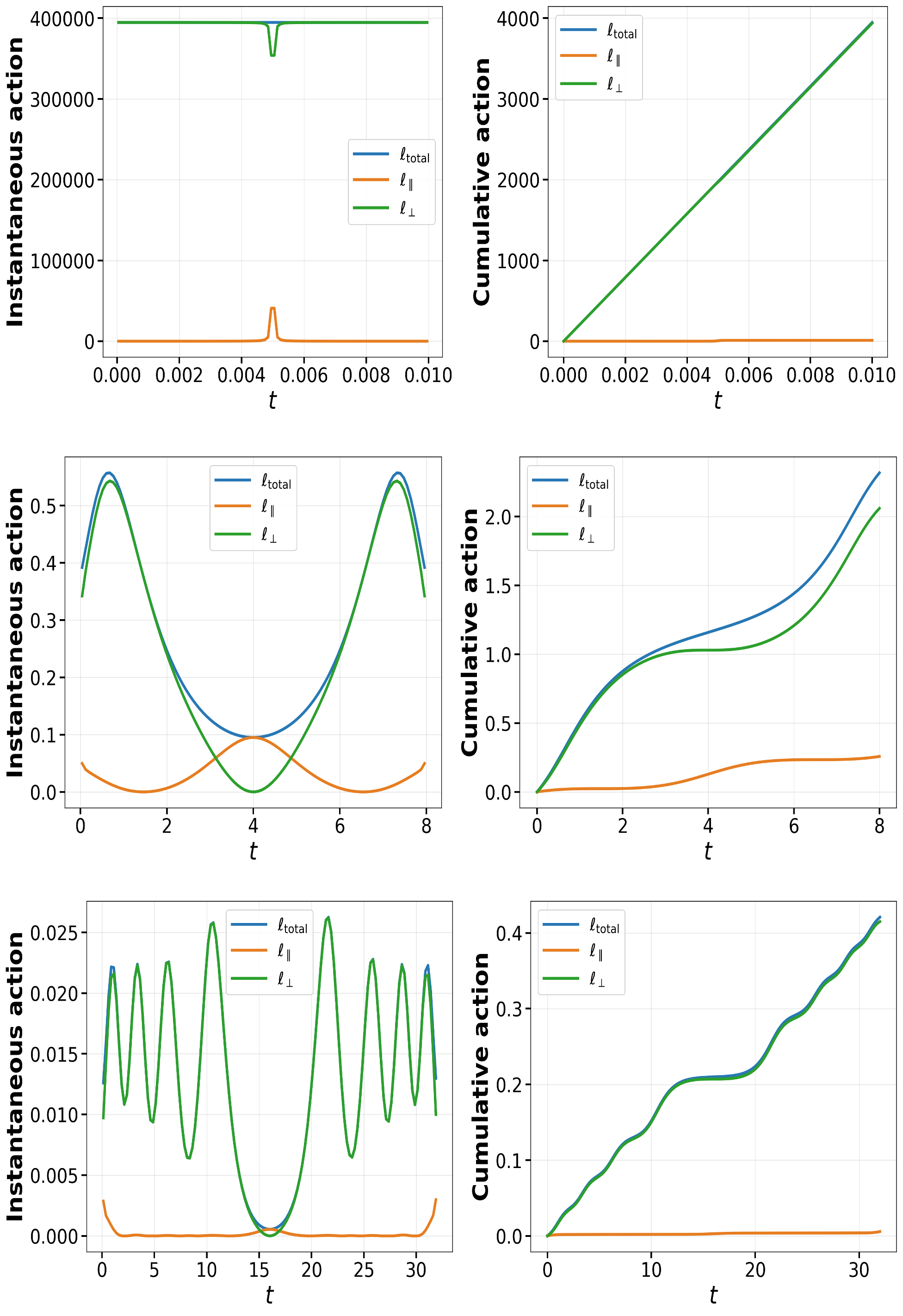}
    \caption{Control-cost decomposition for the numerical reference paths
    at $T=0.01$, $8$, and $32$ (top to bottom). The components are defined
    relative to the local fluid velocity, using the same discrete projections
    and quadrature as for the hybrid paths. Final values are listed in
    Eq.~\eqref{eq:reference_cost_values}.}
    \label{fig:baseline_decomp}
\end{figure*}

Figure~\ref{fig:baseline_decomp} shows the cumulative control costs
for the numerical reference paths between neighboring vortex centers.
Using the same midpoint projections and sums as for the hybrid paths
[Eqs.~\eqref{eq:discrete_control_samples}--\eqref{eq:discrete_control_cost_split}],
we obtain the final values
\begin{equation}
\begin{array}{c|rrr}
 T & \widehat L_T & \widehat L_{\parallel} & \widehat L_{\perp}\\ \hline
 0.01 & 3947.82 & 10.2619 & 3937.56\\
 8 & 2.31642 & 0.257712 & 2.05871\\
 32 & 0.420824 & 0.00579198 & 0.415032
\end{array}
    \label{eq:reference_cost_values}
\end{equation}
As for the hybrid paths, the normal component accounts for most of
the cost at all three travel times, while the fraction spent along
streamlines first rises and then falls, taking values of approximately
$0.26\%$, $11.13\%$, and $1.38\%$. At $T=32$, the hybrid
along-streamline cost is about $21\%$ below the reference value,
although the total actions differ by only $0.20\%$. Because the
along-streamline component contributes only a small fraction of the
action, its relative difference can be much larger than that in the
total.

\clearpage
\bibliography{references_revised}

\end{document}